\documentclass[11pt]{article}
\usepackage{amsmath,amsthm,amssymb}

\newcommand{\Q}{\mathbb{Q}}
\newcommand{\R}{\mathbb{R}}
\newcommand{\C}{\mathbb{C}}
\newcommand{\Z}{\mathbb{Z}}
\newcommand{\OK}{\mathcal{O}_K}
\newcommand{\cS}{\mathcal{S}}
\newcommand{\cA}{\mathcal{A}}
\newcommand{\Lint}{\mathcal{L}_{\mathrm{int}}}
\newcommand{\disc}{\operatorname{disc}}

\newcommand{\fr}{\operatorname{fr}}
\newcommand{\sort}{\operatorname{sort}}

\title{Periodicity of the complex $\sin^2$-algorithm for integral lattices in cubic fields of signature $(1,1)$}
\author{Ludovic Tagnon\thanks{\raggedright Independent researcher. ORCID: \href{https://orcid.org/0009-0000-6456-3476}{0009-0000-6456-3476}. Email: \texttt{ludovic.tn.ry@gmail.com}.}}
\date{December 27, 2026}

\usepackage{booktabs}
\usepackage{longtable}
\usepackage[hidelinks]{hyperref}
\hypersetup{pdftitle={Periodicity of the complex sin\textasciicircum 2-algorithm for integral lattices in cubic fields of signature (1,1)},pdfauthor={Ludovic Tagnon},pdfsubject={},pdfkeywords={},pdfcreator={LaTeX},pdfproducer={pdfTeX}}
\expandafter\def\expandafter\UrlBreaks\expandafter{\UrlBreaks\do a\do b\do c\do d\do e\do f\do g\do h\do i\do j\do k\do l\do m\do n\do o\do p\do q\do r\do s\do t\do u\do v\do w\do x\do y\do z\do A\do B\do C\do D\do E\do F\do G\do H\do I\do J\do K\do L\do M\do N\do O\do P\do Q\do R\do S\do T\do U\do V\do W\do X\do Y\do Z\do 0\do 1\do 2\do 3\do 4\do 5\do 6\do 7\do 8\do 9}
\begin{document}
\renewcommand{\S}{\ensuremath{\mathsection}}
\theoremstyle{plain}
\newtheorem{theorem}{Theorem}[section]
\newtheorem{lemma}[theorem]{Lemma}
\newtheorem{proposition}[theorem]{Proposition}
\theoremstyle{definition}
\newtheorem{definition}[theorem]{Definition}
\theoremstyle{plain}
\newcommand{\norm}[1]{\lVert#1\rVert}
\newcommand{\nint}{\operatorname{nint}}
\newcommand{\al}{\mathrm{al}}
\newcommand{\ph}{\Phi}
\newcommand{\eps}{\varepsilon}
\newcommand{\mc}{m_{\mathrm c}}
\newcommand{\gh}{\gamma_*}
\theoremstyle{plain}
\newtheorem{corollary}[theorem]{Corollary}
\theoremstyle{remark}
\newtheorem{remark}[theorem]{Remark}
\theoremstyle{plain}
\maketitle
\vspace{-2\baselineskip}
\begin{abstract}
The complex $\sin^2$-algorithm acts on a real vector together with a complex companion vector, which for a real cubic vector is given by a complex embedding of the cubic field. For every cubic field $K$ of signature $(1,1)$ and every integral lattice of rank three in $K$, orders included, we prove that the selected greedy orbit of every admissible sorted basis is eventually projectively periodic, with eventually periodic move labels and sorting permutations; equivalently, this holds for every real vector with positive, $\Q$-linearly independent coordinates whose ratios lie in such a field. The proof is written and uses no computer-assisted step; it has not been mechanized. The dictionary $\sin^2\alpha=1/m^2$, where $m$ is the conformal module, relates the algorithm to the extension of the $\sin^2$-algorithm to non-totally-real cubic vectors by Karpenkov~\cite{Ka26}, whose proof of periodicity uses an inequality with a computer-assisted proof. Section~\ref{sec:ka26-relation} gives a written proof of that inequality for $\sin^2\alpha<1/6084$, where that paper has $400/10201$. No periodicity is claimed for totally real cubic fields, and no field-independent bound on the period or height is claimed.
\end{abstract}
\par
\noindent\textit{Keywords.} {\raggedright multidimensional continued fractions, $\sin^2$-algorithm, cubic fields, units, periodicity.\par}
\section{Introduction}\label{sec:merged-introduction}
The complex $\sin^2$-algorithm studied here acts on frames: a real vector together with a complex companion vector, which for a real cubic vector is given by a complex embedding of the cubic field. For this algorithm, the paper establishes the following. For every cubic field $K$ of signature $(1,1)$ and every integral lattice of rank three in $K$, orders included, the selected greedy orbit of every admissible sorted basis is eventually projectively periodic, with eventually periodic move labels and sorting permutations; equivalently, the same holds for every real vector whose coordinates are positive and linearly independent over $\Q$ and whose ratios lie in a cubic field of signature $(1,1)$ (Theorem~\ref{thm:merged-direct}).

In~\cite{Ka26}, Karpenkov carries his $\sin^2$-algorithm of~\cite{Ka24} over to cubic vectors whose conjugate vectors are not all real, and proves that, for every such vector, the algorithm becomes periodic after finitely many steps. The geometric inequality~\cite[Theorem~1.17]{Ka26}, an ingredient of that proof, has a computer-assisted proof by exact rational computations over $16507$ boxes. Section~\ref{sec:ka26-relation} relates the two algorithms through the dictionary $\sin^2\alpha=1/m^2$, where $m$ is the conformal module defined below, and gives a written proof of that inequality for $\sin^2\alpha<1/6084$ (Corollary~\ref{cor:ka26-threshold}).

\subsection*{The algorithm in one block}\label{sec:algorithm-block}
$K$ is a cubic field of signature $(1,1)$, $\sigma_r$ its real embedding, $\sigma_c$ one of its complex embeddings, $\OK$ its ring of integers.
Let $\Lint(K)=\{L\subseteq\OK:\ L\text{ free of rank }3,\ \Q L=K\}$, and let $\cS(L)$ be the set of $\Z$-bases $s=(u_1,u_2,u_3)$ of $L$ with $x_1>x_2>x_3>0$, $x_i=\sigma_r(u_i)$.
We write $\sigma_r(s)=(\sigma_r(u_1),\sigma_r(u_2),\sigma_r(u_3))$ for a triple $s=(u_1,u_2,u_3)$ of elements of $K$.
Put $U^+=\{\varepsilon\in\OK^\times:\sigma_r(\varepsilon)>0\}$ and $U_L^+=\{\varepsilon\in U^+:\varepsilon L=L\}$.
For a triple $s$ of elements of $K$, $H(s)=\max_i|N_{K/\Q}(u_i)|$ and $\delta(s)=|\disc(u_1,u_2,u_3)|^{1/2}$.
Put $\varphi=(1+\sqrt5)/2$.
A frame is $s=(x,a,c)$, $x,a,c\in\R^3$, $\det(x,a,c)\ne0$; it is sorted if $x_1>x_2>x_3>0$.
For $y\ne0$, $P_y$ is the orthogonal projection onto $y^\perp$.
The conformal module is \[m(s)=\frac{\bigl(\|P_xa\|^2+\|P_xc\|^2\bigr)\|x\|}{2|\det(x,a,c)|}\ge1,\] and $s$ is isotropic when $m(s)=1$.
The frame of a triple $s=(u_1,u_2,u_3)$ forming a $\Q$-basis of $K$ is $\fr(s)=(x,a,c)$ with $x_i=\sigma_r(u_i)$, $a_i+ic_i=\sigma_c(u_i)$; it is a frame because $\det(x,a+ic,a-ic)=-2i\det(x,a,c)$ and the square of the left side is $\disc(u_1,u_2,u_3)\neq0$.
In particular, for the frame of a triple, $2|\det(x,a,c)|=\delta(s)$. For any frame, with $w=P_xa+iP_xc$, $T=\|w\|^2$ and $A_\perp=\|P_xa\times P_xc\|$, one has $|\det(x,a,c)|=\|x\|A_\perp$ and $m(s)=T/(2A_\perp)$.
We write $m(s)$ for $m(\fr(s))$.
The moves are $V(A,B,g)$, $A,B,g\in\Z_{\ge0}$, $(A,B,g)\ne(0,0,0)$, and $W$: \[V(A,B,g)=\begin{pmatrix}1&-g&gB-A\\0&1&-B\\0&0&1\end{pmatrix},\qquad W=\begin{pmatrix}1&-1&0\\0&1&0\\-1&1&1\end{pmatrix}.\]
A move $D$ acts on a frame by $Ds=(Dx,Da,Dc)$ and on a triple $(u_1,u_2,u_3)$ as an integer matrix, so that $\fr(Ds)=D\fr(s)$.
At a sorted frame the window is the set of $V(A,B,g)$ with \[\begin{gathered}0\le A\le\lfloor x_1/x_3\rfloor,\qquad 0\le B\le\lfloor x_2/x_3\rfloor,\\0\le g\le\left\lfloor\frac{x_1/x_3-A}{x_2/x_3-B}\right\rfloor,\qquad x_2/x_3-B>0,\qquad Vx>0,\end{gathered}\] together with $W$ when $x_3>x_1-x_2>0$.
The catalogue $\cA(s)$ is the window minus the moves $D$ with $Ds$ isotropic.
Given a total order $\prec$ on labels and a sorted frame $s$ whose coordinates $x_1,x_2,x_3$ are $\Q$-linearly independent, the rule selects $D(s)\in\cA(s)$ minimizing $m(Ds)$, exact ties being broken by $\prec$; $\Pi(s)$ is the permutation sorting $Ds$ decreasingly, and $F(s)=\Pi(s)D(s)s$.
The tie rule gives a tied $W$ priority over tied $V$ moves and orders tied $V$ moves lexicographically by $(A,B,g)$.
A run is $(s_t)_{t\ge0}$ with $s_t=F^t(s_0)$; we write $m_t=m(s_t)$, $D_t=D(s_t)$, $\Pi_t=\Pi(s_t)$ and $F_t=\Pi_tD_t$, so that $s_{t+1}=F_ts_t$.
Its augmented digit at time $t$ is $(D_t,\Pi_t)$.
Signature $(1,1)$ means one real embedding and one conjugate pair of complex embeddings.
For any frame, put $\nu=a+ic$, $n_1=x\times\nu$, $n_2=x\times\bar\nu$, with bilinear cross and dot products on $\C^3$. For a non-isotropic candidate frame, the score is \[\operatorname{score}(s)=\operatorname{Re}\frac{\langle n_1\times n_2,n_1\times n_2\rangle}{\langle n_1,n_1\rangle\langle n_2,n_2\rangle}=-\frac1{m(s)^2-1},\] so selecting the most negative score is exactly minimizing $m$.
For reference, one full step of the deterministic algorithm:
\begin{quote}\small
Input: a frame $s=(x,a,c)$ (possibly from a lattice basis) with positive, $\Q$-linearly independent $x_i$.\par
1. Sort $s$ so that $x_1>x_2>x_3$; require all three positive.
\par
2. Enumerate the window: $V(A,B,g)$ over the integer ranges above, and $W$ if $x_3>x_1-x_2>0$.
\par
3. For each candidate state, discard it if $\langle n_1,n_1\rangle=0$; otherwise compute its score.
\par
4. Select the candidate of most negative score; on an exact tie, apply the declared ordering.
\par
5. Output the digit ($V(A,B,g)$ or $W$) and the new state $F(s)$; the sorting permutation is not part of this move digit.
\par
\end{quote}

\subsection*{The theorem}
\begin{theorem}[Lattices and real cubic vectors]\label{thm:merged-direct}
Let $L\in\Lint(K)$, $s_0\in\cS(L)$, $\prec$ the tie rule above, and $s_t=F^t(s_0)$.
Then:
\begin{enumerate}
\item[\textup{(i)}] $F$ maps $\cS(L)$ into $\cS(L)$, $\delta(F(s))=\delta(s)$, and for every $s\in\cS(L)$ with $m(s)\ge10^6$, \[m(F(s))\le\max\Bigl(\tfrac{50}{51}m(s),10^6\Bigr),\] that is, $(\mathrm C_1)$ with $\gamma=51/50$, threshold $10^6$ and $\kappa=1$ on $\cS(L)$, with constants independent of $K$, $L$ and $s$;
\item[\textup{(ii)}] $m(s_t)\le M^*$ and $H(s_t)\le B$ for all $t$, where
\[M^*:=\varphi^2\max(m(s_0),10^6)\] and \[B:=\max\bigl(H(s_0),C_H(M^*,\delta(s_0))\bigr),\] with
\[C_H(M^*,\delta)=\max(8M^*\delta,4C_1^2),\] \[C_1=4(M^*\delta)^{3/2}/c^{*3}\quad\text{and}\quad c^*=1/40,\] the constants of the height descent theorem of \S\ref{sec:merged-descent};
\item[\textup{(iii)}] there exist $t_0\ge0$, $P\ge1$ and $\varepsilon\in U_L^+$ with $0<\sigma_r(\varepsilon)<1$ such that $s_{t+P}=\varepsilon s_t$ for $t\ge t_0$; the labels $D_t$ and the permutations $\Pi_t$ are $P$-periodic from $t_0$ on; $U_L^+$ is infinite cyclic, $U_L^+=\langle\eta_L\rangle$ with $\sigma_r(\eta_L)>1$, and $\varepsilon=\eta_L^{j}$ with $j\le-1$;
\item[\textup{(iv)}] \emph{Vector form.} Call $v\in\R^3$ a positive real cubic vector of the non-totally-real case if $v_1,v_2,v_3>0$ are $\Q$-linearly independent and $v_2/v_1,v_3/v_1$ lie in a cubic subfield of $\R$ of signature $(1,1)$.
For such $v$, sorted decreasingly, take for $K$ this subfield, with $\sigma_r$ the inclusion: there are $L\in\Lint(K)$, $s_0\in\cS(L)$ and $h>0$ with $v=h\,\sigma_r(s_0)$; for two such choices, and either complex embedding, the real rows $\sigma_r(s_t)$ of the two runs are positive multiples of each other at every $t$, with the same labels and permutations; hence $v_t:=h\,\sigma_r(s_t)$ satisfies $v_{t+P}=\sigma_r(\varepsilon)v_t$ for $t\ge t_0$.
Conversely, for every cubic field $K$ of signature $(1,1)$, every $L\in\Lint(K)$ and every $s\in\cS(L)$, $\sigma_r(s)$ is such a vector.
\end{enumerate}
No multiplicative closure of $L$ is assumed: $L$ need not be an order.
\end{theorem}

Theorem~\ref{thm:merged-direct} is proved in Sections~\ref{sec:merged-invariants}--\ref{sec:merged-assembly} and Appendix~\ref{app:hand-coverage}. The proof is written and uses no computer-assisted step. It has not been mechanized.

Version~5 of~\cite{Ta26c} (28~October 2026) proves eventual projective periodicity of the selected greedy orbit for every admissible initial state of every order of every cubic field of signature $(1,1)$, with the same threshold $10^6$; there, the one-step contraction on the states of orders rests on closed-form arguments and on exact rational certificates replayed by program. Here the one-step contraction is proved by hand for every analytic state with $p-q\ne1$ and $m\ge10^6$ (Corollary~\ref{cor:contraction-module}) and does not use these certificates, and Theorem~\ref{thm:merged-direct} covers every integral lattice of rank three in $K$, orders included.

\subsection*{Status vocabulary}
The status \emph{proved (written, not mechanized)} means that a complete written proof is given in this paper and that this proof has not been mechanized.

\subsection*{What is not claimed}
No periodicity is claimed for totally real cubic fields.
Nothing is claimed for non-admissible seeds or triples of zero determinant.
No bound on $P$ or the height uniform in the field is asserted.
We make no claim about the canonical-cycle conjecture $\mathrm C^*$ \cite[Conjecture~4.2]{Ta26a}.

\subsection*{Related work}
By Lagrange's theorem, the continued fraction of a real number is eventually periodic if and only if the number is a quadratic irrationality.
Hermite's question on cubic irrationalities goes back to his letters to Jacobi~\cite{He1850}; the classical algorithmic responses are the Jacobi--Perron algorithm and its multidimensional relatives, for which Perron's memoir~\cite{Pe1907} and Schweiger's monograph~\cite{Schw00} are the standard references, and whose geometry is developed in~\cite{Ka13}.
Geometrically, periodicity is available: the Klein sail of a totally real cubic field is periodic under totally positive units preserving the lattice \cite{GL08,Ts83}, the period operators being the integer matrices of multiplication by these units.
In a different direction, Aggarwal and Andritsch~\cite{AA26} study the statistics of the faces of Klein sails in $\R^3$: for almost every sail they prove a Gauss--Kuzmin type equidistribution of the integer-affine types of the faces, and they show that suitably normalized averages over the periodic sails attached to an order of a totally real cubic field converge to the same measure, on finitely supported test functions, as the discriminant of the order tends to infinity; the question there is the distribution of the faces of sails, whereas the question here is the periodicity of an algorithm.
Karpenkov's $\sin^2$-algorithm gives a deterministic Jacobi--Perron type procedure with a periodicity theorem for totally real cubic fields~\cite{Ka22,Ka24}.

Periodic algorithms producing the fundamental unit in fields of unit rank one go back to Vorono\"i and were generalized by Buchmann~\cite{Bu85a,Bu85b} to all fields of unit rank one, including complex cubic fields; these algorithms take a field or an order as input.
Karpenkov's heuristic algebraic periodicity detecting algorithm is observed to cycle on cubic data with complex conjugate roots~\cite[Example~2.11]{Ka22}; the complex case is discussed separately~\cite[Conjecture~2 and Remark~2.12]{Ka22}, and the rank-one Dirichlet-group structure appears in~\cite[Example~4.2]{Ka22}.
Periodic Jacobi--Perron expansions appear in~\cite{AR11}, and a family of multidimensional continued fraction algorithms gives periodic expansions for certain pairs of cubic irrationals~\cite{Da14}.

Lattice normalizations (Hermite normal form) and the algorithmic number theory of cubic orders follow standard practice~\cite{Co93}.

\subsection*{Reading guide}
Section~\ref{sec:merged-introduction} fixes the states, moves, exact window, catalogue, tie rule, score and conformal module. Section~\ref{sec:merged-invariants} gives the analytic states, the facts (F1)--(F5), the closed form of the score, conformal selection, the dual identity and non-isotropy. Section~\ref{sec:merged-descent} gives the height decomposition, soft rebound, the integral floor, height descent and finiteness.
Section~\ref{sec:merged-onestep} supplies the one-step contraction, and Section~\ref{sec:merged-assembly} assembles it into the proof of Theorem~\ref{thm:merged-direct}.
The reading path of that proof is the algorithm and the statement of Theorem~\ref{thm:merged-direct} in this section, Sections~\ref{sec:merged-invariants}--\ref{sec:merged-assembly} and Appendix~\ref{app:hand-coverage}; Table~\ref{tab:appuis-direct}, after Section~\ref{sec:merged-assembly}, lists the theorem and selected ingredients of its proof, with their place.
Lemma~\ref{lem:A} (lattice bases) is cited in the proof of Theorem~\ref{thm:merged-direct}.
The subsection \lq\lq Consequences\rq\rq\ after the proof of Theorem~\ref{thm:merged-direct} contains Proposition~\ref{prop:s8-regulator-free}, Corollary~\ref{cor:Lp} and Proposition~\ref{prop:T}.
Section~\ref{sec:ka26-relation} relates the algorithm to that of~\cite{Ka26}, and Section~\ref{sec:merged-discussion} discusses uniformity in the field and the periodicity conjecture of~\cite{Ta26a}.
Appendix~\ref{app:notation} gives the notation, Appendix~\ref{app:hand-coverage} gives the statements of the hand coverage with their proofs, and Appendix~\ref{app:complements} gives complements to Sections~\ref{sec:merged-descent} and~\ref{sec:merged-assembly}.
\emph{Correspondence with the deposited preprints}, the correspondence between the statements of the preprints~\cite{Ta26a,Ta26b,Ta26c} and those of this paper, is given in an ancillary file: it lists 119 statements and gives for each, when applicable, a corresponding statement of this paper or a location in this paper for some or all of its content.
\section{Exact invariants of the algorithm}\label{sec:merged-invariants}

\noindent Frames, moves, the window, the catalogue, the selection rule, runs and augmented digits are those of \S1 (\emph{The algorithm in one block}); this section gives their exact properties.
Selecting the most negative score is exactly selecting the smallest conformal module: the Lagrange identity gives the score a closed form, and, for a non-isotropic frame $(x,a,c)$ of conformal module $m$, the Gram matrix of $(x\times a,x\times c)$ gives $\lvert\mathrm{score}\rvert=1/(m^2-1)$, an exact identity with no constants (Lemma~\ref{lem:closed-score}, Proposition~\ref{prop:conformal}).
This selection depends neither on the scale nor on the choice of the complex embedding: the module is invariant under permutations, real rescaling, multiplication of the complex companion $a+ic$ by a nonzero complex number, and conjugation, and the window depends only on the ratios of the coordinates ((F2), (F4)).
For the frame of a triple forming a $\Q$-basis of $K$, $\langle n_1,n_1\rangle$ is the discriminant of the triple times the image, under a complex embedding, of an element of $K$ whose real image is a sum of three real squares, not all zero; hence no candidate of its window is isotropic (Theorems~\ref{thm:dual} and~\ref{thm:noniso}).
The section also gives the analytic states and the facts (F1)--(F5); these facts are used from \S3 on.

\noindent\textbf{Status.} Every statement of this section is \emph{proved (written, not mechanized)}; none rests on a computer-assisted step.

An analytic state is represented by $z=(x,w)$, where
\[
 x=(p,q,1),\quad p>q>1,\quad w\in\C^3,\quad x\cdot w=0,
 \qquad A_\perp=\norm{\Re w\times\Im w}>0.
\]
The product $x\cdot w$ is bilinear; complex norms are
Hermitian.
For a real vector $y$, $\lvert y\rvert=\norm y$ is its Euclidean norm.
For a frame $(x,a,c)$, $w=P_xa+iP_xc$ (\S1) is its \emph{transverse part} and $T=\norm w^2$ its \emph{transverse energy}.
For a frame $s'$, $\sort(s')$ is a frame $\Pi s'$, with $\Pi$ a permutation matrix, whose real row is nonincreasing (any order within ties).
$\overline{\sigma_c}$, also written $\bar\sigma_c$, is the complex embedding conjugate to $\sigma_c$.
The module of $z$ is $m(z)=T/(2A_\perp)$, with $T=\norm w^2$.
We recenter after a move $D$:
\[
 x'=Dx,\qquad
 w'=Dw-\frac{x'\cdot Dw}{\norm{x'}^2}x',\qquad m_D(z)=m(x',w').
\]
Here $m(x',w')$ is given by the same formula; its denominator is nonzero because $D$ is invertible.

For a frame, $A_\perp=\|P_xa\times P_xc\|\le\|P_xa\|\,\|P_xc\|\le\tfrac12\bigl(\|P_xa\|^2+\|P_xc\|^2\bigr)=\tfrac12T$, so $m(s)=T/(2A_\perp)\ge1$, with equality exactly when $P_xa$ and $P_xc$ are orthogonal and of equal length; the same holds for an analytic state, with $\Re w$ and $\Im w$ in place of $P_xa$ and $P_xc$.

\smallskip\noindent\textbf{(F1) Window and positivity.}
\emph{Let $x_1>x_2>x_3>0$ and let $D$ be a move.  Then $D$ lies in the window
at $x$ if and only if $Dx>0$.  If the coordinates of $x$ are
$\Q$-linearly independent, then $Dx\ge0$ implies $Dx>0$, and the window is
the set of $V(A,B,g)$ satisfying the three displayed integer ranges, together
with $W$ when $x_3>x_1-x_2>0$.}

\noindent\emph{Proof.}  For $V=V(A,B,g)$, $Vx=(x_1-g(x_2-Bx_3)-Ax_3,\
x_2-Bx_3,\ x_3)$.  If $Vx>0$, then $x_2/x_3-B>0$, so $B\le\lfloor
x_2/x_3\rfloor$; next $g(x_2/x_3-B)<x_1/x_3-A$ with $g\ge0$ gives
$A<x_1/x_3$, hence $A\le\lfloor x_1/x_3\rfloor$, and
$g<(x_1/x_3-A)/(x_2/x_3-B)$, hence $g$ lies in its range.  The converse is
part of the definition of the window.  For $W$, $Wx=(x_1-x_2,\ x_2,\
x_3-x_1+x_2)$, and $Wx>0$ is $x_3>x_1-x_2>0$.  If the coordinates of $x$ are
$\Q$-independent and $Dx\ge0$, each coordinate of $Dx$ is $r\cdot x$ for a
nonzero integer row $r$ of the invertible matrix $D$, hence nonzero, so
$Dx>0$.  Finally, under $\Q$-independence the ranges imply positivity: $B\le
\lfloor x_2/x_3\rfloor$ gives $x_2-Bx_3\ge0$, and equality would be a
rational relation; $A\le\lfloor x_1/x_3\rfloor$ and the range of $g$ give
$x_1-gx_2+(gB-A)x_3\ge0$, and equality would be a rational relation with
coefficient $1$ on $x_1$. \qed

\smallskip\noindent\textbf{(F2) Invariances of the module.}
\emph{Let $s=(x,a,c)$ be a frame, $\nu=a+ic$.
(i) For a permutation matrix $\Pi$, $m(\Pi s)=m(s)$; for $r>0$ and
$\mu\in\C^\times$, the frame $s^{r,\mu}=(rx,\Re(\mu\nu),\Im(\mu\nu))$ has
$m(s^{r,\mu})=m(s)$; the frame $(x,a,-c)$ has module $m(s)$.
(ii) For $J_{\mathrm{lin}}\in\mathrm{GL}_3(\R)$, $P_{J_{\mathrm{lin}}x}(J_{\mathrm{lin}}a)=P_{J_{\mathrm{lin}}x}(J_{\mathrm{lin}}P_xa)$ and
$P_{J_{\mathrm{lin}}x}(J_{\mathrm{lin}}c)=P_{J_{\mathrm{lin}}x}(J_{\mathrm{lin}}P_xc)$.
(iii) Let $s$ be sorted and put $z=(x/x_3,\ \mu(P_xa+iP_xc))$ with
$\mu\in\C^\times$.  Then $z$ is an analytic state (\S2),
$m(z)=m(s)$, and for every move $D$,
$m_D(z)=m(Ds)=m(\sort(Ds))$, where $m_D(z)$ is the module after the raw move,
then exact recentering (\S2).}

\noindent\emph{Proof.} (i) A permutation is orthogonal, preserves norms,
commutes with the projections up to relabeling and changes $\det$ by a sign.
Multiplication of $\nu$ by $\mu$ acts on the pair $(P_xa,P_xc)$ by the real
$2\times2$ matrix of multiplication by $\mu$, a similarity of ratio $|\mu|$:
the sum of squared norms and $|\det(x,a,c)|$ are multiplied by $|\mu|^2$.
Replacing $x$ by $rx$ leaves $P_x$ unchanged and multiplies $\|x\|$ and
$|\det|$ by $r$.  Replacing $c$ by $-c$ changes neither norm nor $|\det|$.
(ii) $a=P_xa+\alpha x$ for some $\alpha\in\R$, so $J_{\mathrm{lin}}a=J_{\mathrm{lin}}P_xa+\alpha J_{\mathrm{lin}}x$ and
$P_{J_{\mathrm{lin}}x}$ kills $J_{\mathrm{lin}}x$.  (iii) $x/x_3=(p,q,1)$ with $p>q>1$; $w=\mu(P_xa+iP_xc)$
satisfies $x\cdot w=0$, and $\Re w\times\Im w\ne0$ because
$\det(x,a,c)=\det(x,P_xa,P_xc)\ne0$.  The module of \S2 is
$T/(2A_\perp)$ for $(x/x_3,w)$, which is the module of the frame
$(x/x_3,\Re w,\Im w)$ by the identity $|\det(x,P_xa,P_xc)|=\|x\|A_\perp$ of
\S1; by (i) it equals $m(s)$.  In the recentering of \S2,
$w'$ is $P_{x'}$
applied to the real and imaginary parts of $Dw$, and $m_D(z)=m(x',w')$; by
(ii) and (i) this is $m(Ds)$, and the final sorting preserves this module by (i). \qed

\smallskip\noindent\textbf{(F3) Coordinate sum.}
\emph{If $x_1>x_2>x_3>0$ and $D$ lies in the window, then
$\sum_i(Dx)_i<\sum_ix_i$.}

\noindent\emph{Proof.} For $V(A,B,g)$ the decrease is
$g(x_2-Bx_3)+(A+B)x_3$, which is $\ge0$ and vanishes only if $g=0$ and
$A=B=0$, excluded.  For $W$ the sum of $Wx$ is $x_2+x_3$, a decrease of
$x_1>0$. \qed

\smallskip\noindent\textbf{(F4) Equivariance.}
\emph{Let $s$ be a sorted frame whose coordinates $x_1,x_2,x_3$ are
$\Q$-linearly independent, $r>0$, $\mu\in\C^\times$.  The windows at
$x$ and $rx$ coincide, as do the catalogues at $s$ and $s^{r,\mu}$ (so both selections are defined or neither is), and for a fixed $\prec$,
$D(s^{r,\mu})=D(s)$, $\Pi(s^{r,\mu})=\Pi(s)$, $F(s^{r,\mu})=F(s)^{r,\mu}$;
the same holds for $(x,a,-c)$ in place of $s^{r,\mu}$.  Consequently, for a
triple $s$ forming a $\Q$-basis with sorted frame and $\lambda\in K^\times$ with
$\sigma_r(\lambda)>0$, $F(\lambda s)=\lambda F(s)$ with the same label and
permutation, and replacing $\sigma_c$ by $\overline{\sigma_c}$ changes no
selection.}

\noindent\emph{Proof.} The window conditions involve only the ratios $x_i/x_j$.
For every move $D$, $D\,s^{r,\mu}=(Ds)^{r,\mu}$, so by (F2)(i) all candidate
modules, hence all isotropy statuses, coincide, and the sorting permutations of
$Dx$ and $rDx$ coincide.  The selected label is therefore the same, and so is
$\Pi$.  For triples, $\fr(\lambda s)=\fr(s)^{\sigma_r(\lambda),\sigma_c(\lambda)}$,
and conjugating $\sigma_c$ replaces $c$ by $-c$. \qed

\smallskip\noindent\textbf{(F5) Rebound of the head difference.}
\emph{Let $s$ be a sorted frame, $H=V(0,0,1)$ and
$\varphi=(1+\sqrt5)/2$.  Then $H$ lies in the window and $m(Hs)\le\varphi^2
m(s)$.}

\noindent\emph{Proof.} $Hx=(x_1-x_2,x_2,x_3)>0$, so $H$ lies in the window by
(F1).  Put $w=P_xa+iP_xc\in\C^3$, $T=\|w\|^2$, and
$T'_0=|w_1-w_2|^2+|w_2|^2+|w_3|^2=\|Hw\|^2$.  With $\varphi^2=\varphi+1$,
hence $\varphi^3-\varphi=\varphi^2$ and $\varphi^3-2\varphi=1$,
\[
\begin{aligned}
\varphi^3T-\varphi T'_0
&=(\varphi^3-\varphi)|w_1|^2+(\varphi^3-2\varphi)|w_2|^2
+2\varphi\Re(w_1\bar w_2)+(\varphi^3-\varphi)|w_3|^2\\
&=|\varphi w_1+w_2|^2+\varphi^2|w_3|^2\ge0,
\end{aligned}
\]
so $T'_0\le\varphi^2T$.  By (F2)(ii) the transverse part of $Hs$ is
$P_{Hx}(Hw)$, of squared norm at most $T'_0$; $|\det|$ is unchanged since
$\det H=1$; and $\|Hx\|\le\|x\|$ because $0<x_1-x_2<x_1$.  Hence
$m(Hs)\le\varphi^2T\|x\|/(2|\det(x,a,c)|)=\varphi^2m(s)$. \qed

\begin{lemma}[closed form and negativity of the score]\label{lem:closed-score}
Let \(s'\) be a frame with \(\langle n_1,n_1\rangle\ne0\). Then

\[
\operatorname{score}(s') =
-\frac{|\det(x,\nu,\bar\nu)|^2\,|x|^2}
{|\langle n_1,n_1\rangle|^2}
\qquad(\langle n_1,n_1\rangle\ne 0).
\]
In particular the score is real and strictly negative.
\end{lemma}

\begin{proof}
Since \(x\) is real, \(n_2=\bar n_1\). The Lagrange identity \((a\times b)\times(a\times c)=a\cdot\det(a,b,c)\) (a polynomial identity, valid for the bilinear products over \(\mathbb{C}\)) gives \(n_1\times n_2=x\cdot\det(x,\nu,\bar{\nu})\), and \(\det(x,\nu,\bar{\nu})\) is purely imaginary because conjugation swaps \(\nu\) and \(\bar{\nu}\), hence negates it. The displayed formula follows. Finally, \(\det(x,\nu,\bar\nu)=-2i\det(x,a,c)\neq0\) because \(s'\) is a frame, and the denominator is nonzero by hypothesis.
\end{proof}

\begin{proposition}[the selection rule is conformal]\label{prop:conformal}
For every frame $s'$, $\lvert\langle n_1,n_1\rangle\rvert^2=\lvert x\rvert^4(T^2-4A_\perp^2)$; hence $\langle n_1,n_1\rangle\ne0$ if and only if $m(s')>1$, that is, if and only if $s'$ is not isotropic. If $m(s')>1$, then
\[
\lvert\mathrm{score}(s')\rvert\;=\;\frac{1}{m(s')^2-1}\;,
\]
an exact identity with no constants. Hence selecting the most negative score
is \emph{exactly} minimizing the conformal module $m$.
\end{proposition}

\begin{proof}
Write $n_1=x\times\nu=x\times a+i\,x\times c$, and let $G$ be the Gram
matrix of $(x\times a,x\times c)$. Then
$\lvert\langle n_1,n_1\rangle\rvert^2=(\lvert x\times a\rvert^2-\lvert x
\times c\rvert^2)^2+4\langle x\times a,x\times c\rangle^2=
(\operatorname{tr}G)^2-4\det G$. Parallel components drop out of cross
products, so $\operatorname{tr}G=\lvert x\rvert^2(\lvert P_xa\rvert^2+
\lvert P_xc\rvert^2)=\lvert x\rvert^2T$, while by Lagrange
$\det G=\lvert(x\times a)\times(x\times c)\rvert^2=\lvert x\rvert^2
\det(x,a,c)^2=\lvert x\rvert^4A_\perp^2$. Hence
$\lvert\langle n_1,n_1\rangle\rvert^2=\lvert x\rvert^4(T^2-4A_\perp^2)$.
Since $T=2m(s')A_\perp$ with $A_\perp>0$ and $m(s')\ge1$, this vanishes exactly when $m(s')=1$, which proves the first assertion; let now $m(s')>1$.
The closed form of the score (Lemma~\ref{lem:closed-score}) and
$\lvert\det(x,\nu,\bar\nu)\rvert^2=4\det(x,a,c)^2=4\lvert x\rvert^2
A_\perp^2$ give
\[
\lvert\mathrm{score}(s')\rvert
=\frac{\lvert\det(x,\nu,\bar\nu)\rvert^2\lvert x\rvert^2}
{\lvert\langle n_1,n_1\rangle\rvert^2}
=\frac{4\lvert x\rvert^4A_\perp^2}{\lvert x\rvert^4(T^2-4A_\perp^2)}
=\frac{1}{(T/2A_\perp)^2-1}\;. \qedhere
\]
\end{proof}

For a triple $u=(u_1,u_2,u_3)$ forming a $\Q$-basis of $K$, let $(u_1^\vee,u_2^\vee,u_3^\vee)$ denote the trace-dual basis
of $(u_1,u_2,u_3)$, i.e.\ $\mathrm{Tr}_{K/\mathbb{Q}}(u_iu_j^\vee)=\delta_{ij}$,
and set
\[
Q:=u_1^2+u_2^2+u_3^2\in K,\qquad
Q^\vee:=(u_1^\vee)^2+(u_2^\vee)^2+(u_3^\vee)^2\in K .
\]

Let $E\in\mathbb{C}^{3\times 3}$ be the embedding matrix $E_{i\sigma}=\sigma(u_i)$,
$\sigma\in\{\sigma_r,\sigma_c,\overline{\sigma_c}\}$.

\begin{theorem}[dual identity]\label{thm:dual}
Let $u=(u_1,u_2,u_3)$ be a triple forming a $\Q$-basis of $K$, with $\fr(u)=(x,a,c)$, $\nu=a+ic$ and $n_1=x\times\nu$. Then
\[
\langle n_1,n_1\rangle \;=\; \mathrm{disc}(u_1,u_2,u_3)\cdot
\overline{\sigma_c}\!\left(Q^\vee\right),
\]
and consequently the score of the algorithm satisfies
\[
\lvert\mathrm{score}(\fr(u))\rvert \;=\;
\frac{\sigma_r(Q)}{\lvert\mathrm{disc}(u)\rvert\cdot\lvert\sigma_c(Q^\vee)\rvert^{2}} .
\]
\end{theorem}

\begin{proof}
By the bilinear Lagrange
identity, $\langle x\times\nu,x\times\nu\rangle=B_{rr}B_{cc}-B_{rc}^2$ where
$B_{\sigma\tau}=\sum_i\sigma(u_i)\tau(u_i)=(E^{\mathsf T}E)_{\sigma\tau}$, the indices $r,c,\bar c$ standing for $\sigma_r,\sigma_c,\overline{\sigma_c}$. This
is the $(\bar c,\bar c)$ cofactor of the Gram matrix $E^{\mathsf T}E$, hence
equals $\det(E)^2\cdot\big[(E^{\mathsf T}E)^{-1}\big]_{\bar c\bar c}
=\det(E)^2\sum_i (E^{-1})_{\bar c,i}^2$. Trace duality reads
$E\cdot\big(\sigma(u_j^\vee)\big)_{j,\sigma}^{\mathsf T}=I$, so the rows of $E^{-1}$ are
the embeddings of the dual basis: $(E^{-1})_{\sigma,j}=\sigma(u_j^\vee)$.
Since $\overline{\sigma_c}$ is a field morphism,
$\sum_i\overline{\sigma_c}(u_i^\vee)^2=\overline{\sigma_c}(Q^\vee)$, and
$\det(E)^2=\mathrm{disc}(u)$. As $\langle n_1,n_1\rangle\ne0$ by Theorem~\ref{thm:noniso} (whose proof does not use the score formula), the score formula follows from the closed form of
Lemma~\ref{lem:closed-score}, $\lvert\mathrm{score}\rvert=\lvert\det(x,\nu,\bar\nu)
\rvert^2\lvert x\rvert^2/\lvert\langle n_1,n_1\rangle\rvert^2$, together with
$\lvert\det(x,\nu,\bar\nu)\rvert^2=\lvert\mathrm{disc}(u)\rvert$ and
$\lvert x\rvert^2=\sigma_r(Q)$.
\end{proof}

\begin{theorem}[non-isotropy]\label{thm:noniso}
For every triple $u=(u_1,u_2,u_3)$ forming a $\Q$-basis of $K$, with $\fr(u)=(x,a,c)$ and $\nu=a+ic$, $\langle x\times\nu,x\times\nu\rangle\neq0$. In particular the isotropy exclusion never fires: if $\fr(u)$ is sorted, its catalogue is its whole window.
\end{theorem}

\begin{proof}
$\sigma_r(Q^\vee)=\sum_i\sigma_r(u_i^\vee)^2$ is a sum of three real squares; it
vanishes only if the $\sigma_r$-row of $E^{-1}$ vanishes, contradicting
invertibility. Hence $Q^\vee\neq 0$ in $K$, and since $\overline{\sigma_c}$ is
injective, $\overline{\sigma_c}(Q^\vee)\neq 0$; also $\mathrm{disc}(u)\neq 0$.
Apply Theorem~\ref{thm:dual}.
For the second assertion, let $D$ lie in the window at $x$: $Du$ is a $\Q$-basis of $K$ and $\fr(Du)=D\fr(u)$, so $D\fr(u)$ is not isotropic, by the first assertion and Proposition~\ref{prop:conformal}.
\end{proof}

\section{Descent and finiteness}\label{sec:merged-descent}

\noindent For triples of elements of an order of $K$ that form a $\Q$-basis of $K$, this section shows that along a run whose conformal module stays bounded a step can raise the height only up to a fixed threshold, and that bounded module, bounded height and fixed discriminant leave only finitely many such triples with positive, strictly decreasing real images, up to multiplication by the positive units of the order.
The reason is integrality: the norm of a nonzero element of an order is a nonzero integer, hence at least $1$ in absolute value.
It gives a floor under each coordinate.
Above the threshold, a relative deviation of fixed size on a component can only occur at bounded height; otherwise, writing the components before the move as nonnegative integral combinations, with unit diagonal, of those after it shows that no norm increases.
Modulo the units, a normalization, a lower bound on the coordinates (established in the finiteness proof itself) and the height bound confine the embeddings to a box, in which the integer coordinates take finitely many values.
\S5 uses these results.

\noindent\textbf{Status.} Every statement of this section is \emph{proved (written, not mechanized)}; none rests on a computer-assisted step.

\noindent Throughout this section $O\subseteq\OK$ is an order of $K$, and $N(u)=N_{K/\Q}(u)=\sigma_r(u)\lvert\sigma_c(u)\rvert^2$ for $u\in K$; as the elements of $O$ are algebraic integers (integrality), $\lvert N(u)\rvert\ge1$ for every nonzero $u\in O$.
A \emph{state} is a triple $s=(u_1,u_2,u_3)$ of elements of $O$ forming a $\Q$-basis of $K$, with $x_i=\sigma_r(u_i)$; it is \emph{admissible} if $x_1,x_2,x_3>0$, and \emph{sorted} if $x_1>x_2>x_3$.
States are sorted unless stated otherwise; the arrival state $s'=Ds$ of a move $D$ is taken before sorting, and primed letters denote its quantities.
For a state $s$, $\fr(s)=(x,a,c)$ is its frame (\S1), $\nu=a+ic$, and $T$, $A_\perp$, $m=m(s)$, $\delta=\delta(s)$ and $H=H(s)$ are as in \S1; put $\hat x=x/\lvert x\rvert$ and $r=x_1/x_3$.
The \emph{Rayleigh center} of $s$ is $\bar\zeta=\langle x,\nu\rangle/\lvert x\rvert^2$, and $w=\nu-\bar\zeta x=P_xa+iP_xc$ has the entries $w_i=\sigma_c(u_i)-\bar\zeta x_i$, the deviations, so that $\sum_ix_iw_i=0$ and $T=\lVert w\rVert^2$.
The quantities $H$, $m$, $\delta$, $\lvert x\rvert$ and $\bar\zeta$ do not depend on the order of the entries, and $\delta(Ds)=\delta(s)$ for every move $D$, a move being an integer matrix of determinant~$1$.
An \emph{orbit} is a run $(s_t)_{t\ge0}$ (\S1) from a sorted admissible state $s_0$; by (F1), (F5) and the non-isotropy theorem of \S2, every $s_t$ is a sorted admissible state whose catalogue is its whole window, and $\delta(s_t)=\delta(s_0)$.
A statement with the hypothesis $m(s)\le m^*$ holds for every constant $m^*\ge1$.

\begin{proposition}[height decomposition]\label{prop:height}
Let $s$ be a sorted admissible state. With $H(s):=\max_i\lvert N(u_i)\rvert$ and $\bar\zeta$ the Rayleigh center,
\[
H(s)\;\le\;2\,\lvert\bar\zeta\rvert^{2}\,x_1^{3}
\;+\;2\,m\,\delta\;\le\;2\,\lvert\bar\zeta\rvert^{2}\,
\lvert x\rvert^{3}\;+\;2\,m\,\delta .
\]
Thus along any portion of orbit where $\lvert\bar\zeta\rvert^2\lvert x\rvert^3$
and $m$ stay bounded, the arithmetic height stays bounded ---
the bridge between the height descent theorem and the finiteness theorem below.
\end{proposition}

\begin{proof}
$\lvert N(u_i)\rvert=x_i\lvert\sigma_c(u_i)\rvert^2=
x_i\lvert\bar\zeta x_i+w_i\rvert^2\le
2x_i(\lvert\bar\zeta\rvert^2x_i^2+\lvert w_i\rvert^2)\le
2\lvert\bar\zeta\rvert^2x_1^3+2x_1T$, and $x_1T\le\lvert x\rvert\cdot
m\delta/\lvert x\rvert=m\delta$, $x_1\le\lvert x\rvert$.
\end{proof}

\begin{definition}[core contraction]\label{hyp:core}
A set $\mathcal S$ of sorted admissible states satisfies \emph{Hypothesis (C$_\kappa$)} if there exist $\gamma>1$,
$m_{\mathrm{thr}}\ge1$ and a step bound $\kappa\in\mathbb{N}$ (the subscript of the
hypothesis' name; $\kappa$ is a step count, unrelated to the field $K$)
such that from every $s\in\mathcal S$ with
$m(s)\ge m_{\mathrm{thr}}$, the orbit of the algorithm itself --- the successive
min-$m$ selections, not an auxiliary witness path --- reaches
$m\le\max(m(s)/\gamma,\,m_{\mathrm{thr}})$ within at most $\kappa$ steps. The notation
(C$_1$) denotes the one-step form.
\end{definition}

\begin{lemma}[soft rebound, unconditional]\label{lem:soft}
For every integral admissible state $s$, the selected move satisfies
\[
m(s')\;\le\;\varphi^2\,m(s),\qquad \varphi^2=\frac{3+\sqrt5}{2}=2.618\ldots.
\]
\end{lemma}

\begin{proof}
By (F5), the head-difference candidate $V(0,0,1)$ lies in the window and $m(V(0,0,1)s)\le\varphi^2m(s)$; by Theorem~\ref{thm:noniso} it lies in the catalogue, and the min-$m$ selection does at least as well.
\end{proof}

\begin{lemma}[integral floor]\label{lem:ifloor}
For any admissible state with $m(s)\le m^*$ and any component $u_i$,
\[
x_i\;\ge\;\min\Bigl(\frac{1}{4T},\ (4\lvert\bar\zeta\rvert^2)^{-1/3}\Bigr)
\;\ge\;\min\Bigl(\frac{\lvert x\rvert}{4m^*\delta},\
(4\lvert\bar\zeta\rvert^2)^{-1/3}\Bigr).
\]
\end{lemma}

\begin{proof}
$1\le \lvert N(u_i)\rvert=x_i\lvert\bar\zeta x_i+w_i\rvert^2\le
4x_i\max(\lvert\bar\zeta\rvert^2x_i^2,\lvert w_i\rvert^2)$; if the
first term dominates, $x_i\ge(4\lvert\bar\zeta\rvert^2)^{-1/3}$;
otherwise $x_i\ge1/(4\lvert w_i\rvert^2)\ge1/(4T)\ge
\lvert x\rvert/(4m^*\delta)$ using $\lvert w_i\rvert^2\le T\le
m^*\delta/\lvert x\rvert$.
If $\bar\zeta=0$, only the second case occurs, and $(4\lvert\bar\zeta\rvert^2)^{-1/3}$ is read as $+\infty$.
\end{proof}

Let $m^*$ be any constant bounding the module along the orbit under
consideration. All quantities below are those of the \emph{arrival} state
$s'$ of a step $s\to s'$ (backward comparison); put
$Z:=\lvert\bar\zeta'\rvert$. In the high-height argument below
$H(s')>C_H\ge8m^*\delta$ forces $Z>0$, so the componentwise key ratios
$\kappa_i':=\lvert w_i'\rvert/(Zx_i')$ are then defined. Fix $c^*:=1/40$,
$C_1:=4(m^*\delta)^{3/2}/c^{*3}$ and
$C_H:=\max(8m^*\delta,\,4C_1^2)$.
In the proof below, Proposition~\ref{prop:height} and Lemma~\ref{lem:ifloor} are applied at $s'$ after sorting, that is, with $x_1'$ read as $\max_ix_i'$; and $H(s_{t+1})=H(s')$ for $s=s_t$ and $s'=D_ts_t$.

\begin{theorem}[height descent]\label{thm:hdescent}
For any orbit with $m(s_t)\le m^*$ for all $t$,
$H(s_{t+1})\le\max(H(s_t),C_H)$. Consequently
$H(s_t)\le\max(H(s_0),C_H)$ for all $t$.
\end{theorem}

\begin{proof}
Suppose $H':=H(s')>C_H$; we show $H'\le H:=H(s)$. By the first
inequality of Proposition~\ref{prop:height} at $s'$,
$H'\le2Z^2x_1'^3+2m^*\delta$, so $Z^2x_1'^3\ge(H'-2m^*\delta)/2\ge
H'/4$ since $H'>C_H\ge8m^*\delta$.

\emph{Case 1: some $\kappa_i'\ge c^*$.} Since $w_i'$ is a component of
the transverse vector, $\lvert w_i'\rvert\le\sqrt{T'}\le
\sqrt{m^*\delta/\lvert x'\rvert}$, whence
$Z\,x_i'\sqrt{\lvert x'\rvert}\le\sqrt{m^*\delta}/c^*$.
Lemma~\ref{lem:ifloor} at $s'$ gives
$x_i'\ge\min\bigl(\lvert x'\rvert/(4m^*\delta),\,
(4Z^2)^{-1/3}\bigr)$. If the first branch holds, substituting
$x_i'\ge\lvert x'\rvert/(4m^*\delta)$ into the bound on $Zx_i'\sqrt{\lvert x'\rvert}$ gives
$Z\lvert x'\rvert^{3/2}\le4m^*\delta\cdot Zx_i'\sqrt{\lvert x'
\rvert}\le4(m^*\delta)^{3/2}/c^*\le C_1$; if the second, then
$Z^{1/3}\sqrt{\lvert x'\rvert}\le4^{1/3}\sqrt{m^*\delta}/c^*$ and
cubing gives $Z\lvert x'\rvert^{3/2}\le4(m^*\delta)^{3/2}/c^{*3}\le
C_1$. Neither computation depends on the index $i$. But
$Z\lvert x'\rvert^{3/2}\ge Zx_1'^{3/2}\ge\sqrt{H'}/2$, so
$H'\le4C_1^2\le C_H$ --- contradicting $H'>C_H$. (A relative deviation of
size $c^*$ on \emph{any} component can only occur at bounded height.)

\emph{Case 2: all $\kappa_i'<c^*$ (the compensated regime).} Write
$\sigma_c(u_i')=\bar\zeta'x_i'(1+\varepsilon_i)$; by definition of
$\kappa_i'$, $\lvert\varepsilon_i\rvert=\kappa_i'<c^*$ for every $i$.
By the explicit inverses below, the components of $s$ are nonnegative integral
combinations of those of $s'$ with unit diagonal: $u_j=\sum_k
C_{jk}u_k'$ where $C=\bigl(\begin{smallmatrix}1&g&A\\0&1&B\\0&0&1
\end{smallmatrix}\bigr)$ for a move $V(A,B,g)$ and
$C=\bigl(\begin{smallmatrix}1&1&0\\0&1&0\\1&0&1\end{smallmatrix}\bigr)$
for the move $W$; in both cases $C_{jk}\in\mathbb{Z}_{\ge0}$ and
$C_{jj}=1$. Applying $\sigma_r$ and $\sigma_c$:
$x_j=\sum_kC_{jk}x_k'$ exactly, and
$\sigma_c(u_j)=\bar\zeta'x_j(1+\bar\varepsilon_j)$ where
$\bar\varepsilon_j=\sum_kC_{jk}x_k'\varepsilon_k/x_j$ is the
$x'$-weighted average, so $\lvert\bar\varepsilon_j\rvert<c^*$ as well.
Set $\rho_j:=(x_j-x_j')/x_j\in[0,1)$, the relative bite of component
$j$. Since the diagonal is $1$, the foreign part of the average (its terms $k\ne j$) has
total weight exactly $\rho_j$, whence
$\lvert\varepsilon_j-\bar\varepsilon_j\rvert
\le\lvert\varepsilon_j\rvert\rho_j+c^*\rho_j\le2c^*\rho_j$.
Moreover $(1-\rho_j)^2\le1$ and, as $\rho_j^2\le\rho_j$, $\bigl(1+\tfrac{2c^*\rho_j}{1-c^*}\bigr)^2\le1+\tfrac{4c^*\rho_j}{(1-c^*)^2}\le1+7c^*\rho_j$, which gives the factor $1+7c^*\rho_j$ below.
Therefore
\[
\begin{aligned}
\frac{\lvert N(u_j')\rvert}{\lvert N(u_j)\rvert}
&=\Bigl(\frac{x_j'}{x_j}\Bigr)^{3}
\frac{\lvert1+\varepsilon_j\rvert^{2}}{\lvert1+\bar\varepsilon_j\rvert^{2}}
\le(1-\rho_j)^{3}\Bigl(1+\frac{2c^*\rho_j}{1-c^*}\Bigr)^{2}\\
&\le(1-\rho_j)\bigl(1+7c^*\rho_j\bigr)
\le1-\rho_j(1-7c^*)\;\le\;1,
\end{aligned}
\]
with strict inequality whenever $\rho_j>0$ (here $c^*=1/40<1/7$), and
$\lvert N(u_j')\rvert=\lvert N(u_j)\rvert$ when $\rho_j=0$ (then the foreign weight vanishes and
$u_j=u_j'$, as $x_k'>0$). Thus no component's height increases under
the backward pairing, uniformly over both move types:
$H'=\max_j\lvert N(u_j')\rvert\le\max_j\lvert N(u_j)\rvert=H$.
\end{proof}

Let $U_O^+=\{\varepsilon\in O^\times:\sigma_r(\varepsilon)>0\}$. By Dirichlet's unit theorem $\OK^\times$ is $\{\pm1\}$ times an infinite cyclic group, and $[\OK^\times:O^\times]<\infty$~\cite[Ch.~I, \S12, Theorem~12.12, p.~81]{Neu99}; hence $U_O^+$ is infinite cyclic, generated by a unique $\eta_O$ with $\sigma_r(\eta_O)>1$. Set $\mathrm{Reg}_O:=\log\sigma_r(\eta_O)>0$. The action $u\mapsto\eta_O^ku$ preserves admissibility, sorting, $\lvert N(u_i)\rvert$, $m$ and $\delta$: for $\lambda=\eta_O^k$, $\fr(\lambda s)=\fr(s)^{\sigma_r(\lambda),\sigma_c(\lambda)}$ (proof of (F4)) with $\sigma_r(\lambda)\lvert\sigma_c(\lambda)\rvert^2=\lvert N(\lambda)\rvert=1$, so (F2)(i) and its proof keep $m$ and $\delta=2\lvert\det(x,a,c)\rvert$.

For $m^*\ge1$, $B\ge1$ and $\delta_0>0$ put $X_0:=\sqrt3\,B^{1/3}e^{\mathrm{Reg}_O}$ and $x_*:=\min\bigl(1,\bigl[(3B)^{1/2}+(m^*\delta_0)^{1/2}\bigr]^{-2}\bigr)$; let $(\omega_k)$ be a $\mathbb{Z}$-basis of $O$, $\Xi=(\sigma_j(\omega_k))$ its embedding matrix (row $j$, column $k$, with $(\sigma_1,\sigma_2,\sigma_3)=(\sigma_r,\sigma_c,\overline{\sigma_c})$), and $C_O:=\max_k\sum_j\lvert(\Xi^{-1})_{kj}\rvert$.

\begin{theorem}[finiteness]\label{thm:finiteness}
For all $m^*\ge1$, $B\ge1$, and $\delta_0>0$, the set
\[
\begin{aligned}
S(m^*,B,\delta_0):={}&\{\,s=(u_1,u_2,u_3)\ \text{admissible sorted triple of elements of }O:\\
&\ \ m(s)\le m^*,\ \lvert N(u_i)\rvert\le B,\ \delta(s)=\delta_0\,\}
\end{aligned}
\]
is finite modulo $\langle\eta_O\rangle$, with the explicit bound
\[
\#\bigl(S(m^*,B,\delta_0)/\langle\eta_O\rangle\bigr)\le
\bigl(2C_O\max(X_0,(B/x_*)^{1/2})+1\bigr)^{9}
\]
in the notation above.
\end{theorem}

\begin{proof}
Throughout, $x_i=\sigma_r(u_i)>0$ sorted decreasingly, and (integrality)
\begin{equation}\label{eq:F2}
1\le x_i\lvert\sigma_c(u_i)\rvert^2=\lvert N(u_i)\rvert\le B .
\end{equation}

\emph{Step 1 (normalization).} $t_1:=\log(x_1/\lvert N(u_1)\rvert^{1/3})$ is
translated by $k\,\mathrm{Reg}_O$ under $u\mapsto\eta_O^ku$; choose the unique
representative with $t_1\in[0,\mathrm{Reg}_O)$. For it,
\[
1\le\lvert N(u_1)\rvert^{1/3}\le x_1\le B^{1/3}e^{\mathrm{Reg}_O},
\qquad
1\le x_1\le\lvert x\rvert\le\sqrt3\,x_1,
\]
\[
\sqrt3\,x_1\le\sqrt3\,B^{1/3}e^{\mathrm{Reg}_O}=X_0 .
\]
All subsequent bounds concern this representative --- which is what
finiteness modulo $\langle\eta_O\rangle$ requires.

\emph{Step 2 (lower bound on $x_3$).} Write $\nu=(\alpha+i\beta)\hat x+
w$, $R=(\alpha^2+\beta^2)^{1/2}$, $T=\lVert w\rVert^2$; recall
$T=m\delta/\lvert x\rvert\le m^*\delta$ using $\lvert x\rvert\ge1$. Four
links:
\[
\lvert\sigma_c(u_3)\rvert\ge x_3^{-1/2},\qquad
\lvert\sigma_c(u_3)\rvert\le R\,\frac{x_3}{\lvert x\rvert}+T^{1/2},
\]
\[
R\le\Bigl(\sum_i\tfrac{B}{x_i}\Bigr)^{1/2}\!\le\Bigl(\tfrac{3B}{x_3}
\Bigr)^{1/2},\qquad
T^{1/2}\le(m^*\delta)^{1/2},
\]
the first and third by \eqref{eq:F2} (with $x_3=\min_i x_i$), the second by
the orthogonal decomposition and the triangle inequality. Chaining (all terms
positive, $x_3/\lvert x\rvert\le x_3$):
$x_3^{-1/2}\le(3Bx_3)^{1/2}+(m^*\delta)^{1/2}$, whence if $x_3\le 1$,
\[
x_3\;\ge\;x_*=\min\Bigl(1,\bigl[(3B)^{1/2}+(m^*\delta)^{1/2}\bigr]^{-2}
\Bigr)\qquad(\delta=\delta(s)=\delta_0).
\]

\emph{Step 3 (compactness).} For all $i$: $x_*\le x_i\le X_0$ and
$\lvert\sigma_c(u_i)\rvert\le(B/x_*)^{1/2}$. With the $\mathbb{Z}$-basis $(\omega_k)$ of $O$ and its embedding matrix $\Xi$ as above,
the integer coordinates of $u_i$ are $\Xi^{-1}(\sigma_r(u_i),\sigma_c(u_i),
\bar\sigma_c(u_i))^{\mathsf T}$; taking moduli row by row,
$\lVert\mathrm{coord}(u_i)\rVert_\infty\le
C_O\max(X_0,(B/x_*)^{1/2})$.
Each $u_i$ therefore ranges over an explicit finite set, giving the displayed
bound.
\end{proof}

\section{One-step contraction}\label{sec:merged-onestep}

\noindent This section proves (Corollary~\ref{cor:contraction-module}) that if
an analytic state $z$ with $p-q\ne1$ has $m(z)\ge10^6$, the threshold the proof
uses, some nonidentity strictly admissible move $D$ has $m_D(z)\le(50/51)m(z)$.
At the normalization of the sorted frame of a $\Q$-basis of $K$, $D$ stays in
the catalogue after the filter, so the selected move does at least as well.

\subsection{States and moves}\label{sec:contraction-definitions}
We use the conventions of \S2 for $x\cdot w$, the norms, $T$ and $m$.

Simultaneous permutations and multiplication of $w$ by a nonzero
complex scalar preserve $m$.

\phantomsection\label{x:rounding}
We round half-integers away from zero by setting
\[
 \nint(t)=
 \begin{cases}
   \lfloor t+1/2\rfloor,&t\ge0,\\
   \lceil t-1/2\rceil,&t<0.
 \end{cases}
\]

The move matrices are
\begingroup\footnotesize\setlength{\arraycolsep}{2.5pt}
\begin{equation}\label{x:matrices}
 V(a,b,g)=\begin{pmatrix}1&-g&gb-a\\0&1&-b\\0&0&1\end{pmatrix},
 \quad V(a,b,g)^{-T}=\begin{pmatrix}1&0&0\\g&1&0\\a&b&1\end{pmatrix},
 \quad W=\begin{pmatrix}1&-1&0\\0&1&0\\-1&1&1\end{pmatrix}.
\end{equation}
\endgroup
The digits $a,b,g$ are nonnegative integers. The move $V$ is
strictly admissible if
\begin{equation}\label{x:admissible}
 (a,b,g)\ne(0,0,0),\qquad q-b>0,\qquad
 H_D=p-a-g(q-b)>0.
\end{equation}
Then $Vx=(H_D,q-b,1)$, and the enumeration bounds
$a\le\lfloor p\rfloor$, $b\le\lfloor q\rfloor$,
$g\le\lfloor(p-a)/(q-b)\rfloor$ follow. For $W$, the condition is
$0<p-q<1$, since $Wx=(p-q,q,1-p+q)$.

For an analytic state $z=(x,w)$, $x'$, $w'$ and $m_D(z)=m(x',w')$ are those of the recentering of \S2.
By (F2)(iii), $m_D(z)=m(Ds)=m(\sort(Ds))$ whenever $z$ is the normalization of the sorted frame $s$.
With $c'=x'\times w'$, the filter retains exactly the candidates with $c'\cdot c'\ne0$, equivalently $m_D(z)>1$, by Proposition~\ref{prop:conformal}.
A strictly admissible move has $Dx>0$ by \eqref{x:admissible} and the condition for $W$, so it belongs to the window by (F1).
For the normalization $z$ of the sorted frame of a $\Q$-basis of a cubic field of signature $(1,1)$, Theorem~\ref{thm:noniso} identifies the catalogue of that frame with its whole window.
In the application to an order, the input triple is a $\Z$-basis of the order, as in the paragraph \lq The case of orders\rq\ in \S\ref{sec:merged-assembly}.
Thus a strictly admissible witness $D$ at the normalization $z$ of such a sorted frame $s$ survives the filter, and the minimum-module rule of \S1 (Proposition~\ref{prop:conformal}) gives
\begin{equation}\label{x:greedy}
 m(F(s))\le m_D(z).
\end{equation}
This inequality compares the witness and the selected move for one step from the same state.

Put $c=x\times w$. A complex rotation allows us to write
\[
 c=R_c\xi+iS_c\eta,\quad R_c\ge S_c>0,\quad
 \xi,\eta\in x^\perp,\quad \norm\xi=\norm\eta=1,\quad\xi\cdot\eta=0.
\]
Here the complex rotation replaces \(w\) by \(e^{i\theta}w\) for a suitable real \(\theta\); this changes neither \(m(z)\) nor \(m_D(z)\), since \(w'\) depends complex-linearly on \(w\), and \(S_c>0\) because \(A_\perp>0\).
We choose \(\theta\) such that \(e^{2i\theta}(c\cdot c)\) is real and nonnegative; then the real and imaginary parts of \(e^{i\theta}c\) are orthogonal, and the first is at least as long as the second.
Here the letter $\xi$ denotes the principal axis of the \emph{covector};
the real vector of the state remains $x$. For $\check D=D^{-T}$ and real $d_0\in x^\perp
\setminus\{0\}$, define
\begin{equation}\label{x:phi}
 \ph_D(d_0)=\frac{\norm x}{\norm{Dx}}
       \frac{\norm{\check Dd_0}^2}{\norm{d_0}^2}.
\end{equation}
Every move of \eqref{x:matrices} has determinant \(1\) (\(V(a,b,g)\) is unitriangular and \(\det W=1\)), so \((Du)\times(Dv)=D^{-T}(u\times v)\) for all \(u,v\in\C^3\).
The exterior identity $Dx\times Dw=D^{-T}(x\times w)$ shows that
recentering preserves the transformed covector. Moreover,
$(\check D\xi)\times(\check D\eta)=D(\xi\times\eta)$: the area is multiplied by
$\norm{Dx}/\norm x$.
Since \(\Re w,\Im w\perp x\), one has \(\norm c^2=\norm x^2T\) and \(\norm{\Re c\times\Im c}=\norm x^2A_\perp\), so \(m(z)=\norm c^2/(2\norm{\Re c\times\Im c})=(R_c^2+S_c^2)/(2R_cS_c)\); the same formula at \((x',w')\), with \(c'=\check Dc=R_c\check D\xi+iS_c\check D\eta\), gives \(m_D(z)\).
We therefore obtain the exact identity
\begin{equation}\label{x:decomposition}
 \frac{m_D(z)}{m(z)}=(1-\eps)\ph_D(\xi)+\eps\ph_D(\eta),\quad
 \eps=\frac{S_c^2}{R_c^2+S_c^2},\quad
 \eps(1-\eps)=\frac1{4m^2}.
\end{equation}
Since $0<\eps\le1/2$, we have
$\eps\le1/(2m^2)\le1/(2m)$, and then
\begin{equation}\label{x:finite}
 \eps\le\frac1{4m^2-2m},\qquad
 \frac{m_D(z)}{m(z)}\le\ph_D(\xi)+\frac{\ph_D(\eta)}{4m^2-2m}.
\end{equation}
This formula explicitly retains the variable threshold $m$.

\subsection{Hand proof of coverage}\label{sec:hand-coverage}
\noindent\textbf{Status.} This subsection contains the conventions, the hand coverage theorem and its proof, the full coverage and the contraction corollary with its proof; the statements that the full coverage combines are given in Appendix~\ref{app:hand-coverage}. Every statement of this subsection is \emph{proved (written, not mechanized)}.

\subsubsection{Statement and conventions}\label{hc:0}

This subsection writes \(P,Q\) for \(p,q\) and \(\zeta\) for a covector direction, and a move is \emph{permitted} when it is a move of \eqref{x:matrices} that is strictly admissible in the sense of \eqref{x:admissible} (for \(W\), \(0<P-Q<1\)). Every other letter is local to this subsection, and a letter defined inside a statement is local to it.

Let \(P>Q>1\), \(P-Q\ne1\), \(x=(P,Q,1)\), and \(0\ne\zeta=(u_1,u_2,u_3)\in\R^3,\ \zeta\perp x\); we call the pair \((P,Q)\) a \emph{base}. \S\ref{hc:12} brings together the domains of the various statements to cover the entire domain under consideration. The common constants, with \(K_{\mathrm{tr}}\) denoting a trace bound, are
\[
\gamma_0=\frac{39}{40},\qquad K_{\mathrm{tr}}=600.
\]

Write \(n_0=\|x\|\), \(n_D=\|Dx\|\), \(L=\|\zeta\|^2\), \(J_D=\|D^{-T}\zeta\|^2\), \(\rho=n_D/n_0\). Thus \(\Phi_D=J_D/(\rho L)\). For \(V(a,b,g)\), set \(\beta=Q-b\), \(H=P-a-g\beta\). The outputs and sites are given by
\[
 \begin{gathered}
 Dx=(H,\beta,1),\qquad
 D^{-T}\zeta=(u_1,u_2+g u_1,u_3+a u_1+b u_2),
 \\
 \tau_D=g+\frac{H\beta+i n_D}{1+\beta^2}.
 \end{gathered}
\]
For \(W\), the outputs are \((P-Q,Q,1-P+Q)\) and \((u_1+u_3,u_1+u_2,u_3)\). The condition for a triple to be permitted is \(H,\beta>0\) and \((a,b,g)\ne(0,0,0)\).

For the projective coordinate \(r\), take \(\zeta(r)=(1,-r,-t_r)\), \(t_r=P-Qr\). The direction at infinity has \(u_1=0\). The site \(\tau_0\) is that of the zero triple. Write \(s=(r-\Re\tau_0)/\Im\tau_0\), and \(\xi+i h=(\tau_D-\Re\tau_0)/\Im\tau_0\), with \(h>0\). Completing the square in \(1+(r-g)^2+(P-a-\beta r)^2\) gives
\[
 J_D(r)=(1+\beta^2)(r-\Re\tau_D)^2+\frac{n_D^2}{1+\beta^2}.
\]
The same equality at the zero triple gives \(L\). Dividing these two equalities after normalizing by \(n_D,n_0\) and passing to \(s\) gives
\[
 \Phi_D=\frac{(s-\xi)^2+h^2}{h(1+s^2)},\qquad
 \Phi_D(\infty)=\frac{1}{h},\qquad
 \Theta_D=h+\frac{1+\xi^2}{h}.
\]
At infinity, we took the ratio of the leading coefficients. For the trace, in homogeneous coordinates for \(s\), the normalized input form is the identity. The output form of the ratio is \(h^{-1}\begin{pmatrix}1&-\xi\\-\xi&\xi^2+h^2\end{pmatrix}\), whose trace is indeed \(h+(1+\xi^2)/h\).
For every permitted move \(D\) (triple or \(W\)), \(\Theta_D\) denotes this trace, that is, the trace on the plane \(x^\perp\) of the quadratic form \(\zeta\mapsto J_D/\rho\) relative to the form \(L\).
We also use \(\Theta_D\le\|D^{-T}\|_F^2/\rho\), which holds for triples and \(W\). Indeed, the trace is the sum of the two ratios on an orthonormal basis \((\zeta^{(1)},\zeta^{(2)})\) of the plane
\begin{equation}\label{eq:trace-sum}
 \Theta_D=\Phi_D\bigl(\zeta^{(1)}\bigr)+\Phi_D\bigl(\zeta^{(2)}\bigr),
\end{equation}
and a third unit vector can be added to that basis to compute the Frobenius norm.

\begin{theorem}[Hand coverage]\label{thm:hand-coverage}
Let \(P>Q>1\) with \(P-Q\ne1\), let \(x=(P,Q,1)\), and let \(0\ne\zeta\in\R^3\) satisfy \(\zeta\perp x\). Then some move \(D\) of the permitted family satisfies
\[
 \Phi_D\le\gamma_0=\frac{39}{40}
 \qquad\text{and}\qquad
 \Theta_D\le K_{\mathrm{tr}}=600 .
\]
\end{theorem}
\begin{proof}
\S\ref{hc:12} covers the whole domain.
Each statement used there gives \(\Phi_D\le\gamma_0\), with a trace bound \(9\), \(450\), \(12\), \(10\), \(235\) or \(600\) (Statements B.3, B.6, B.1, B.5, B.7 and B.8), all at most \(K_{\mathrm{tr}}\).
\end{proof}

\subsubsection{Full coverage}\label{hc:12}

The bases \(Q\ge8\) are treated by Statement B.3. For \(1<Q<8\), Statement B.6 treats \(P/Q\ge3\) if \(Q\ge2\), and \(P/Q\ge24/7\) if \(Q<2\). On the complement, we are left with \(P/Q<24/7\). On each base of this complement, \(r=\infty\) and \(r\le0\) are treated by Statements B.1 and B.5, \(0\le r\le P/Q\) by B.7, and \(r>P/Q\) by B.8. Equality at each boundary belongs to at least one covered domain. The wall \(P-Q=1\) is excluded from the outset.

\begin{corollary}[Contraction at large module]\label{cor:contraction-module}
Let $z=(x,w)$ be an analytic state with $x=(p,q,1)$, $p>q>1$ and
$p-q\ne1$. If $m=m(z)\ge10^6$, there is a nonidentity strictly
admissible move $D$ such that
\[
 m_D(z)\le\frac{50}{51}\,m.
\]
\end{corollary}

\begin{proof}
Write $m_D=m_D(z)$. Take a principal axis $\xi$ of the covector
$x\times w$ and the second axis $\eta$ as in the decomposition preceding
\eqref{x:phi}; thus $(\xi,\eta)$ is an orthonormal basis of $x^\perp$.
Theorem~\ref{thm:hand-coverage}, applied with $P=p$, $Q=q$ and
$\zeta=\xi$, gives a strictly admissible move $D$ with
$\ph_D(\xi)\le39/40$ and $\Theta_D\le600$.
In \eqref{x:matrices}, the $(1,2)$ and $(2,3)$
entries of $V(a,b,g)$ are $-g$ and $-b$. If $V(a,b,g)$ were the
identity, both would vanish, and its $(1,3)$ entry $gb-a$ would then
force $a=0$, contrary to \eqref{x:admissible}. The $(1,2)$ entry of
$W$ is $-1$. Thus $D$ is not the identity.
By \eqref{eq:trace-sum} for the basis $(\xi,\eta)$,
$\ph_D(\eta)=\Theta_D-\ph_D(\xi)\le600$. Since $4m^2-2m=2m(2m-1)$
increases for $m\ge10^6$ and is at least $2\cdot10^{12}$ there,
\eqref{x:finite} gives
\[
 \frac{m_D}{m}\le\frac{39}{40}+\frac{600}{2\cdot10^{12}}
 <\frac{39}{40}+\frac{11}{2040}=\frac{50}{51}.
\]
\end{proof}

\section{Proof of the main theorem and consequences}\label{sec:merged-assembly}

\noindent This section proves Theorem~\ref{thm:merged-direct}: finiteness modulo
$U^+$, a return unit in the stabilizer of $L$, the vector form. Without the
regulator, Proposition~\ref{prop:s8-regulator-free} bounds the number of its
triples ($H\le B$, $x_1/x_3\le(8B)^{1/3}$) modulo the positive units of the
order; Corollary~\ref{cor:Lp} is the analogue for $\cS(L)$ and $U_L^+$.

\noindent\textbf{Status.} Theorem~\ref{thm:merged-direct} and Proposition~\ref{prop:T} are \emph{proved (written, not mechanized)}. Table~\ref{tab:appuis-direct} lists Theorem~\ref{thm:merged-direct} and selected ingredients of its proof, with their place. Lemma~\ref{lem:A}, Proposition~\ref{prop:s8-regulator-free} and Corollary~\ref{cor:Lp} are \emph{proved (written, not mechanized)}. Every other statement of this paper used in these proofs is proved (written, not mechanized); remarks and definitions carry no separate proof status.

A \emph{genuine state} is a state arising from a triple $s$ of elements of a cubic field $K$ of signature $(1,1)$ forming a $\Q$-basis of $K$, with sorted frame $\fr(s)$: the frame $\fr(s)$ itself, or an analytic state obtained from it as in (F2)(iii); such a triple $s$ is a \emph{genuine basis}.

\begin{lemma}[lattice bases]\label{lem:A}\leavevmode
Let $L\in\Lint(K)$, $s=(u_1,u_2,u_3)\in\cS(L)$, and let $\prec$ be the tie rule of \S1.
\begin{enumerate}
\item[\textup{(i)}] The coordinates of $x$ are $\Q$-linearly independent, $\fr(s)$ is a sorted frame and a genuine state, and $s$ is a sorted admissible state of \S3 with $O=\OK$.
\item[\textup{(ii)}] For every move $D$ in the window at $x$, the arrival state $Ds$ is not isotropic and $\sort(Ds)$ is strictly sorted.  The catalogue $\cA(s)$ is the whole window, which is finite and nonempty, and
\[
 F(\cS(L))\subseteq\cS(L),\qquad \delta(F(s))=\delta(s).
\]
\item[\textup{(iii)}] Every run $s_t=F^t(s_0)$ with $s_0\in\cS(L)$ and this tie rule is an orbit of \S3 with $O=\OK$, it stays in $\cS(L)$, and $\delta(s_t)=\delta_L$, the common value of $\delta$ on $\cS(L)$.
\end{enumerate}
\end{lemma}

\begin{proof}
Since $L$ has rank $3$ and $\Q L=K$, $(u_1,u_2,u_3)$ is a $\Q$-basis of $K$.
If $\sum q_ix_i=0$ with $q\in\Q^3$, then $\sigma_r(\sum q_iu_i)=0$, so $q=0$ by injectivity of $\sigma_r$: the coordinates of $x$ are $\Q$-linearly independent.
Thus $\fr(s)$ is a sorted frame and a genuine state, and $s$ is a sorted admissible state of \S3 with $O=\OK$, since its entries lie in $\OK$, form a $\Q$-basis of $K$, and have positive, decreasing real embeddings.
By Theorem~\ref{thm:noniso}, for every move $D$ in the window at $x$ the arrival state $Ds$, a $\Q$-basis of $K$, is not isotropic, and $\cA(s)$ is the whole window; the window is finite (bounded integer ranges) and contains $V(0,0,1)$ by (F5).
Let $D$ lie in the window at $x$.  The rows of $D$ are distinct integer vectors, so the coordinates of $Dx$ are pairwise distinct by the $\Q$-independence proved above; they are positive by the definition of the window (\S1), so $\sort(Ds)$ is strictly sorted.
As $D\in\mathrm{GL}_3(\Z)$, $Ds$ is a $\Z$-basis of $L$ and $\disc(Ds)=\det(D)^2\disc(s)$.
Therefore $F(s)\in\cS(L)$ and $\delta(F(s))=\delta(s)$.
Since two $\Z$-bases of $L$ differ by an element of $\mathrm{GL}_3(\Z)$, the same change-of-basis formula gives the common value $\delta_L$ of $\delta(s)$ for $s\in\cS(L)$.
Finally, a run from $s_0\in\cS(L)$ starts at a sorted admissible state of \S3 with $O=\OK$, so it is an orbit of \S3; by (ii) it stays in $\cS(L)$, and $\delta(s_t)=\delta_L$.
\end{proof}

\begin{proof}[Proof of Theorem~\ref{thm:merged-direct}]

\emph{Step 1 (lattice bases, by Lemma~\ref{lem:A}).}
By Lemma~\ref{lem:A}, for every $s\in\cS(L)$ the coordinates of $x$ are $\Q$-linearly
independent, $\fr(s)$ is a sorted frame, $s$ is an admissible state of \S3
with ambient order $\OK$ and $\delta=\delta_L$, and
$F(\cS(L))\subseteq\cS(L)$ with $\delta(F(s))=\delta(s)$.

\emph{Step 2 (one-step contraction).}
Let $s\in\cS(L)$ with $m(s)\ge10^6$, and write $x$ for its real row.
By Lemma~\ref{lem:A}(i), $\fr(s)$ is sorted and the coordinates of $x$
are $\Q$-linearly independent. By (F2)(iii), its normalization $z$
has real row $x/x_3=(p,q,1)$, is an analytic state with $m(z)=m(s)$,
and satisfies $m_N(z)=m(Ns)=m(\sort(Ns))$ for every move $N$.
Here $p>q>1$ because $\fr(s)$ is sorted, and $p-q\ne1$ because
$x_1-x_2-x_3\ne0$ by the $\Q$-linear independence.
Corollary~\ref{cor:contraction-module} gives
a nonidentity strictly admissible move $D$ with $m_D(z)\le(50/51)m(s)$.
In particular $D(x/x_3)>0$, so $Dx=x_3D(x/x_3)>0$ since $x_3>0$.
By (F1), $D$ lies in the window at $x$. By Lemma~\ref{lem:A}(ii),
every move in this window survives the isotropy filter, hence $D\in\cA(s)$.
The selection rule of \S1 minimizes the module over $\cA(s)$ and sorts
the selected image. Thus
\[
 m(F(s))=\min_{N\in\cA(s)}m(Ns)
 \le m_D(z)\le\tfrac{50}{51}m(s)
 \le\max\bigl(\tfrac{50}{51}m(s),10^6\bigr).
\]
Together with Step~1 this proves~(i).

\emph{Step 3 (module cap).}  By Lemma~\ref{lem:A}(i), (iii), every $s\in\cS(L)$ is an integral
admissible state of \S3 with ambient order $\OK$, so Lemma~\ref{lem:soft} gives
$m(F(s))\le\varphi^2m(s)$.  By induction on $t$,
$m(s_t)\le\max(m(s_0),\varphi^2 10^6)\le M^*$: if $m(s_t)\ge10^6$, (i) gives
$m(s_{t+1})\le\max(\frac{50}{51}m(s_t),10^6)$, which is at most the bound; if
$m(s_t)<10^6$, $m(s_{t+1})\le\varphi^2m(s_t)<\varphi^2 10^6$.

\emph{Step 4 (height cap).}  By Lemma~\ref{lem:A}(ii), (iii) and Step~3, $(s_t)$ is an orbit of the
algorithm of \S3 (ambient order $\OK$) with $m(s_t)\le M^*$ for all $t$, and
$\delta(s_t)=\delta(s_0)$.  Theorem~\ref{thm:hdescent}, with $m^*=M^*$,
$c^*=1/40$, $C_1=4(m^*\delta)^{3/2}/c^{*3}$, $C_H=\max(8m^*\delta,4C_1^2)$
(\S3), gives $H(s_t)\le\max(H(s_0),C_H)=B$.  This
proves (ii).

\emph{Step 5 (finiteness in $\OK$ and return in $L$).}  Apply Theorem~\ref{thm:finiteness}, with $O=\OK$, module bound $M^*$, the height bound $B$ and
$\delta_0=\delta(s_0)$.
Its hypotheses hold: $M^*\ge\varphi^2\cdot10^6\ge1$; $B\ge H(s_0)\ge1$, since
$|N(u)|\ge1$ for every nonzero $u\in\OK$ (\S3); and $\delta_0=\delta(s_0)>0$,
since $\disc(s_0)\neq0$.
By Dirichlet's unit theorem $U^+$ is infinite
cyclic, the torsion of $\OK^\times$ being $\{\pm1\}$ because $K$ has a real
embedding; for $O=\OK$, $\eta:=\eta_O$ is the generator of $U^+$
with $\sigma_r(\eta)>1$.
Every $s_t$ is an admissible sorted triple of elements of $\OK$ with
$m\le M^*$, $|N(u_i)|\le B$, $\delta=\delta(s_0)$, so the infinite sequence
$(s_t)$ meets finitely many $\langle\eta\rangle$-classes: there are $t<t'$
and $k\in\Z$ with $s_{t'}=\eta^ks_t$ as ordered triples.  Put
$\varepsilon=\eta^k\in U^+$.  Since $s_t$ and $s_{t'}$ are $\Z$-bases of $L$,
\[
\varepsilon L=\textstyle\sum_i\Z\,\varepsilon u_i(t)=\sum_i\Z\,u_i(t')=L ,
\]
so $\varepsilon\in U_L^+$.
Applying (F3) at each of the $t'-t\ge1$ steps $s_n\mapsto s_{n+1}$, $t\le n<t'$
(the selected move $D_n$ lies in the window at the strictly sorted positive real
row of $s_n$, and $\Pi_n$ leaves the coordinate sum unchanged), we get
$\sum_i\sigma_r(u_i(t'))<\sum_i
\sigma_r(u_i(t))$, so $0<\sigma_r(\varepsilon)<1$.

\emph{Step 6 (propagation).}  For $s\in\cS(L)$, $\varepsilon s\in\cS(L)$
($\varepsilon L=L$, $\sigma_r(\varepsilon)>0$), and by (F4)
$F(\varepsilon s)=\varepsilon F(s)$ with the same label and permutation.
By induction, $s_{n+P}=\varepsilon s_n$ for all $n\ge t_0:=t$, $P:=t'-t$,
with $D_{n+P}=D_n$ and $\Pi_{n+P}=\Pi_n$.

\emph{Step 7 (the stabilizer).}  $U^+=\langle\eta\rangle$ is infinite cyclic
($\sigma_r(\eta)^k=1$ forces $k=0$), so its subgroup $U_L^+$ is cyclic; it
contains $\varepsilon\ne1$, so $U_L^+=\langle\eta_L\rangle$ with
$\sigma_r(\eta_L)>1$, and $\varepsilon=\eta_L^j$ with $j\le-1$ because
$\sigma_r(\varepsilon)<1$.  This proves (iii).

\emph{Step 8 (vector form).}  Let $v$ be as in (iv), sorted,
(sorting preserves the hypotheses of (iv): the coordinates stay positive and
$\Q$-linearly independent, hence pairwise distinct, so the sorted vector is
strictly decreasing; and in the original indexing
$v_j/v_k=(v_j/v_1)/(v_k/v_1)\in K$ for all $j,k$, so all ratios of the sorted
coordinates lie in $K$),
and
$u_i=v_i/v_1\in K$.  The $u_i$ are $\Q$-independent, hence a $\Q$-basis of
$K$.  Choose $N\in\Z_{>0}$ with $Nu_i\in\OK$ for $i=1,2,3$ (every
element of $K$ has a nonzero integer multiple in $\OK$), put
$s_0=(Nu_1,Nu_2,Nu_3)$, $L=\sum_i\Z Nu_i\in\Lint(K)$ and $h=v_1/N$; then
$s_0\in\cS(L)$ and $v=h\,\sigma_r(s_0)$.  If also $v=h'\sigma_r(s_0')$ with
$s_0'\in\cS(L')$, $L'\in\Lint(K)$, then $\sigma_r(s'_{0,i})=(h/h')
\sigma_r(s_{0,i})$ for all $i$; as $\sigma_r$ is the inclusion,
$\lambda:=h/h'=s'_{0,1}/s_{0,1}\in K$, $\lambda>0$, and $s_0'=\lambda s_0$.
By (F4), $F^t(s_0')=\lambda F^t(s_0)$ with the same labels and
permutations, and the choice of complex embedding changes no selection.
The relation $v_{t+P}=\sigma_r(\varepsilon)v_t$ is (iii) multiplied by $h$.
Conversely, for $s\in\cS(L)$ the coordinates of $\sigma_r(s)$ are positive,
$\Q$-independent (by Lemma~\ref{lem:A}(i)) and their ratios lie in $\sigma_r(K)\subset\R$,
a cubic field of signature $(1,1)$. \qedhere

\end{proof}

\noindent\emph{The case of orders.} An order $O$ of $K$, that is, a subring of $K$ containing $1$ that is a free $\Z$-module of rank~$3$, consists of algebraic integers, so $O\in\Lint(K)$; and for $\varepsilon\in U^+$, $\varepsilon O=O$ holds if and only if $\varepsilon\in O^\times$. Theorem~\ref{thm:merged-direct} therefore applies to $L=O$, with $U_O^+=\{\varepsilon\in O^\times:\sigma_r(\varepsilon)>0\}$; for $O=\OK$ this group is $U^+$.
\label{def:assembly-interfaces}We denote by
$\mathcal S(O)$ the set of triples
$s=(u_1,u_2,u_3)$ that are $\mathbb Z$-bases of $O$ and satisfy
\[
 x_1>x_2>x_3>0,\qquad x_i=\sigma_r(u_i).
\]

\subsection*{Consequences}

\begin{proposition}[Regulator-free state count]
\label{prop:s8-regulator-free}
Let \(K\) be a cubic field of signature \((1,1)\), let \(O\subseteq
\mathcal O_K\) be an order, and let \(B\geq1\).  Consider ordered triples
\(s=(u_1,u_2,u_3)\) of nonzero elements of \(O\) which form a
\(\Q\)-basis of \(K\), whose real embeddings satisfy
\[
 x_1\geq x_2\geq x_3>0,
 \quad
 H(s):=\max_i|N_{K/\Q}(u_i)|\leq B,
 \quad
 \frac{x_1}{x_3}\leq R_B:=(8B)^{1/3}.
 \tag{R1}
\]
Put \(n=\lfloor B\rfloor\) and
\[
 A_3(n)=\sum_{\substack{a,b,c\geq1\\abc\leq n}}bc^2,
 \qquad
 c_{\mathrm{cnt}}(B)=1+\left\lfloor
 \frac{\log R_B}{\log(5/4)}
 \right\rfloor.
\]
Then common multiplication by positive units satisfies
\[
 \#\bigl(\{s\text{ satisfying }(R1)\}/O_{>0}^{\times}\bigr)
 \leq A_3(n)^3c_{\mathrm{cnt}}(B)^2
 \leq n^9c_{\mathrm{cnt}}(B)^2.
 \tag{R2}
\]

In particular, suppose a family of sorted admissible states in \(O\) has fixed
\(\delta=|\operatorname{disc}(u_1,u_2,u_3)|^{1/2}\), module at most
\(M_{\mathrm{bd}}\), height at most \(B\), and satisfies the aspect estimate (the
ratio--height bound of Lemma~\ref{lem:rbound})
\[
 \frac{x_1}{x_3}
 \leq\max\bigl(12M_{\mathrm{bd}}\delta,(8H(s))^{1/3}\bigr).
 \tag{R3}
\]
If \(B\geq(6400M_{\mathrm{bd}}\delta)^3\), then (R1) follows and the same count applies.
The bound is independent of the regulator; it is not independent of the
numerical cap \(B\).
\end{proposition}

\noindent The proof is given in Appendix~\ref{app:complements-counting}.

\begin{corollary}[counting for a lattice]\label{cor:Lp}
Let $L\in\Lint(K)$ and $d=[\OK:L]$.  For $B\ge1$ and $R\ge1$ put
$B_L(B,R)=\{s\in\cS(L): H(s)\le B,\ x_1/x_3\le R\}$, $n=\lfloor B\rfloor$,
\[
A_3(n)=\sum_{\substack{a,b,c\ge1\\abc\le n}}bc^2,\qquad
a_3(d)=\sum_{abc=d}bc^2,\qquad
c_{\mathrm{cnt},R}=1+\Bigl\lfloor\frac{\log R}{\log(5/4)}\Bigr\rfloor .
\]
\begin{enumerate}
\item[\textup{(a)}] $\#\bigl(B_L(B,R)/U_L^+\bigr)\le A_3(n)^3c_{\mathrm{cnt},R}^2\le n^9c_{\mathrm{cnt},R}^2$,
for the diagonal action of $U_L^+$.
\item[\textup{(b)}] Let $\delta_L$ be the common value of $\delta(s)$,
$s\in\cS(L)$, and $M_{\mathrm{bd}}\ge1$.  If $B\ge(6400M_{\mathrm{bd}}\delta_L)^3$, every $s\in\cS(L)$
with $m(s)\le M_{\mathrm{bd}}$ and $H(s)\le B$ lies in $B_L(B,(8B)^{1/3})$; hence these
bases form at most
\[
A_3(\lfloor B\rfloor)^3c_{\mathrm{cnt}}(B)^2\le\lfloor B\rfloor^9c_{\mathrm{cnt}}(B)^2,\qquad
c_{\mathrm{cnt}}(B)=1+\Bigl\lfloor\frac{\log(2B^{1/3})}{\log(5/4)}\Bigr\rfloor,
\]
classes modulo $U_L^+$.  This applies to $B=\max(H(s_0),C_H(M_{\mathrm{bd}},\delta_L))$,
$s_0\in\cS(L)$.  No further factor depending on $d$ or on $[U^+:U_L^+]$ occurs.
\item[\textup{(c)}] $\ell:=[U^+:U_L^+]=[\OK^\times:\operatorname{Stab}_{\OK^\times}(L)]
\le a_3(d)\le A_3(d)\le d^3$.
\item[\textup{(d)}] For $K=\Q(\alpha)$, $\alpha^3=\alpha+1$, and
$L=\Z+\Z\alpha+2\Z\alpha^2$: $L$ is not an order, $d=2$ and $\ell=7=a_3(2)$.
\end{enumerate}
\end{corollary}

\noindent\textbf{Status.}\ \emph{Proved (written, not mechanized)}. It does not rest on any computer-assisted step.

\noindent The proof is given in Appendix~\ref{app:complements-counting}.

\noindent Let $f\in\Z[x]$ be a monic irreducible cubic, with one real root $\alpha$ and two non-real roots, and let $K=\Q(\alpha)$, a cubic field of signature $(1,1)$, with $\sigma_r$ the inclusion. A \emph{trajectory} for $f$ is a run $s_t=F^t(s_0)$ of \S1 from a seed $s_0=(u_1,u_2,u_3)\in\Z[\alpha]^3$ whose real embeddings are positive and whose coordinate matrix in the basis $(1,\alpha,\alpha^2)$ has nonzero determinant, of absolute value $d_0$; the seed is relabeled so that $\sigma_r(u_1)>\sigma_r(u_2)>\sigma_r(u_3)$, and the digits of the trajectory are the labels $D_t$. Consider, for $f$:
\begingroup
\settowidth{\leftmargini}{$\mathrm T^*_{\rm proj}(f)$:}
\addtolength{\leftmargini}{\labelsep}
\begin{itemize}
\item[$\mathrm T^*_{\rm proj}(f)$:] every trajectory is defined for every $t\ge0$, and there are $t_1\ge0$, $P\ge1$ and $\lambda\in\OK^\times$ with $\sigma_r(\lambda)>0$, $|N_{K/\Q}(\lambda)|=1$ and $\Q(\lambda)=K$ such that $s_{t+P}=\lambda s_t$ componentwise for $t\ge t_1$, the digit sequence being eventually periodic;
\item[$\mathrm T^*_{\rm lit}(f)$:] the same with $\lambda=1$ and without the condition $\Q(\lambda)=K$.
\end{itemize}
\endgroup

\begin{proposition}[projective periodicity]\label{prop:T}
For every $f$ as above, $\mathrm T^*_{\rm proj}(f)$ holds: for every trajectory with seed $s_0$, Theorem~\ref{thm:merged-direct}, applied to $K$, to $L_0=\Z u_1+\Z u_2+\Z u_3\in\Lint(K)$ and to $s_0$, gives the conclusion with $\lambda=\varepsilon\in U_{L_0}^+$ and $0<\sigma_r(\lambda)<1$. The tie rule is that of \S1.
\end{proposition}

\noindent\textbf{Status.} \emph{Proved (written, not mechanized)}. Every other statement of this paper used in the proof is proved (written, not mechanized).

\begin{proof}
\emph{Quantifiers on $f$.}  $K$ is a cubic field of signature $(1,1)$; $f$ is monic, so $\alpha$ is an algebraic integer and $\Z[\alpha]\subseteq\OK$ is an order.

\emph{Quantifiers on the trajectory.}  As $d_0\ne0$, the entries of $s_0$ form a $\Q$-basis of $K$, and $L_0=\sum_i\Z u_i\subseteq\Z[\alpha]\subseteq\OK$ lies in $\Lint(K)$, with $[\Z[\alpha]:L_0]=d_0$.  By injectivity of $\sigma_r$ the real embeddings of the entries are pairwise distinct, so the relabeled seed is strictly sorted and lies in $\cS(L_0)$.  By Lemma~\ref{lem:A}(ii), the trajectory is defined for every $t\ge0$ and stays in $\cS(L_0)$: it is the run of Theorem~\ref{thm:merged-direct} from $s_0$.

\emph{The return.}  Theorem~\ref{thm:merged-direct}(iii) gives $t_0$, $P$ and $\varepsilon\in U_{L_0}^+$, $0<\sigma_r(\varepsilon)<1$, with $s_{t+P}=\varepsilon s_t$ and $D_{t+P}=D_t$ for $t\ge t_0$; take $t_1=t_0$ and $\lambda=\varepsilon$.  The raw states before relabeling satisfy $D_{t+P}s_{t+P}=\lambda D_ts_t$ for $t\ge t_0$ as well.  Here $\lambda\in\OK^\times$, so $|N_{K/\Q}(\lambda)|=1$; the only rational units are $\pm1$ and $\sigma_r(\lambda)\in(0,1)$, so $\lambda\notin\Q$, and $[K:\Q]=3$ is prime, so $\Q(\lambda)=K$.  Every $f$ and every trajectory were arbitrary.
\end{proof}

\noindent In particular, the conclusion of $\mathrm T^*_{\rm proj}(f)$ holds for the trajectories whose seed is a $\Z$-basis of $\Z[\alpha]$ ($d_0=1$), for which $L_0=\Z[\alpha]$ is an order.

\smallskip\noindent\textbf{Remark.} The periodicity in Proposition~\ref{prop:T} is projective only: by (F3) and the invariance of the coordinate sum under relabeling, $\sum_i\sigma_r(u_i)$ decreases strictly along every trajectory, so $s_{t+P}\ne s_t$ for every $t$ and $P\ge1$, and $\mathrm T^*_{\rm lit}(f)$ fails for every $f$ and every trajectory.

\begingroup
\let\vss\vfil
\setlength{\tabcolsep}{3pt}
\begin{longtable}{p{0.76\textwidth}p{0.16\textwidth}}
\caption{Theorem~\ref{thm:merged-direct} and selected ingredients of its proof, with their place. Every theorem, proposition, lemma, corollary and numbered Statement listed is \emph{proved (written, not mechanized)}; the displays, the conventions and the full coverage have no separate status.}\label{tab:appuis-direct}\\
\toprule
Statement & Place \\
\midrule
\endfirsthead
\toprule
Statement & Place \\
\midrule
\endhead
Theorem~\ref{thm:merged-direct} (Lattices and real cubic vectors) & \S\ref{sec:merged-introduction} \\
Lemma~\ref{lem:closed-score} (closed form and negativity of the score) & \S\ref{sec:merged-invariants} \\
Proposition~\ref{prop:conformal} (the selection rule is conformal) & \S\ref{sec:merged-invariants} \\
Theorem~\ref{thm:dual} (dual identity) & \S\ref{sec:merged-invariants} \\
Theorem~\ref{thm:noniso} (non-isotropy) & \S\ref{sec:merged-invariants} \\
Proposition~\ref{prop:height} (height decomposition) & \S\ref{sec:merged-descent} \\
Lemma~\ref{lem:soft} (soft rebound, unconditional) & \S\ref{sec:merged-descent} \\
Lemma~\ref{lem:ifloor} (integral floor) & \S\ref{sec:merged-descent} \\
Theorem~\ref{thm:hdescent} (height descent) & \S\ref{sec:merged-descent} \\
Theorem~\ref{thm:finiteness} (finiteness) & \S\ref{sec:merged-descent} \\
Display~\eqref{x:matrices} & \S\ref{sec:merged-onestep} \\
Display~\eqref{x:admissible} & \S\ref{sec:merged-onestep} \\
Display~\eqref{x:phi} & \S\ref{sec:merged-onestep} \\
Displays~\eqref{x:decomposition} and~\eqref{x:finite} & \S\ref{sec:merged-onestep} \\
Statement and conventions & \S\ref{hc:0} \\
Theorem~\ref{thm:hand-coverage} (Hand coverage) & \S\ref{sec:merged-onestep} \\
Full coverage & \S\ref{hc:12} \\
Corollary~\ref{cor:contraction-module} (Contraction at large module) & \S\ref{sec:merged-onestep} \\
Lemma~\ref{lem:A} (lattice bases) & \S\ref{sec:merged-assembly} \\
Statement B.1 (Dominance of the third coordinate) & \S\ref{hc:1} \\
Statement B.2 (The residual point in a half-plane) & \S\ref{hc:2} \\
Statement B.3 (Five site bands when \(Q\ge8\)) & \S\ref{hc:4} \\
Statement B.4 (Perturbed similarity and coupled rounding for \(Q/P\le6/25\)) & \S\ref{hc:5} \\
Statement B.5 (Six gain cones for fixed moves) & \S\ref{hc:6} \\
Statement B.6 (Choosing the similarity according to \(Q\)) & \S\ref{hc:7} \\
Statement B.7 (The \(0\le r\le P/Q\) side of the residual domain) & \S\ref{hc:10} \\
Statement B.8 (The \(r>P/Q\) side and the pivot \(Q-1\)) & \S\ref{hc:11} \\
\bottomrule
\end{longtable}
\endgroup

\section{Relation to the algorithm of~\texorpdfstring{\cite{Ka26}}{Karpenkov (arXiv:2611.36470)}}\label{sec:ka26-relation}

\noindent In~\cite{Ka26}, the complex version of the $\sin^2$-algorithm of~\cite{Ka24} uses a Hermitian angle to compare candidate moves.
For cubic vectors in the non-totally-real case, the periodicity result of~\cite{Ka26} addresses the question raised in~\cite{He1850}.
The proof uses the geometric inequality~\cite[Theorem~1.17]{Ka26}. Its verification treats $16507$ boxes by an exact rational computation, carried out with computer assistance. A formalization of the inequality is given in Lean.
The argument in~\cite{Ka26} passes from this inequality to its totally real counterpart, giving a proof of periodicity for the algorithm in~\cite{Ka24}.
Results on the complex $\sin^2$-algorithm of \S1 also appear in the preprints~\cite{Ta26a,Ta26b,Ta26c}; the bibliography lists their public versions with their dates.

This section gives a dictionary between the two algorithms and their differences of definition, proves the inequality of~\cite[Theorem~1.17]{Ka26} for $\sin^2\alpha<1/6084$ (Corollary~\ref{cor:ka26-threshold}), and shows that Theorem~\ref{thm:merged-direct} holds for every fixed tie order (Proposition~\ref{rem:ka26-tie-order}).

\noindent\textbf{Status.} Corollary~\ref{cor:ka26-threshold} and Proposition~\ref{rem:ka26-tie-order} are \emph{proved (written, not mechanized)}.

\subsection*{Dictionary}

\noindent A state of~\cite{Ka26} is a triple $(\xi,\nu,\bar\nu)$ of vectors linearly independent over $\C$, with $\xi=(x,y,z)$ real, $x\ge y\ge z>0$ and $\nu\in\C^3$, taken up to a positive real factor on $\xi$ and a nonzero complex factor on $\nu$ \cite[Definition~1.1]{Ka26}.
Put $x=\xi$ and $\nu=a+ic$ with $a,c\in\R^3$.
Linear independence of $(\xi,\nu,\bar\nu)$ over $\C$ is $\det(x,a,c)\ne0$, so a state of~\cite{Ka26} is represented by a frame $s=(x,a,c)$ with $x_1\ge x_2\ge x_3>0$, and $m(s)$ does not depend on the two factors, by (F2)(i).
The value $\sin^2\alpha(s)$ of~\cite[Definition~1.3]{Ka26} is $1-\lvert\langle n_1,n_1\rangle\rvert^2/\norm{n_1}^4$, with $n_1=x\times\nu$, the bilinear product of \S1 in the numerator and the Hermitian norm in the denominator.
By Proposition~\ref{prop:conformal}, $\lvert\langle n_1,n_1\rangle\rvert^2=\lvert x\rvert^4(T^2-4A_\perp^2)$, and $\norm{n_1}^2=\lvert x\times a\rvert^2+\lvert x\times c\rvert^2=\lvert x\rvert^2T$, as in its proof; with $m(s)=T/(2A_\perp)$ (\S1), this gives
\[
 \sin^2\alpha(s)=\frac{4A_\perp^2}{T^2}=\frac1{m(s)^2}
\]
for every frame, the isotropic case $m(s)=1$ included.
Maximizing $\sin^2\alpha$ is therefore minimizing $m$.
The JP-transformations $V_{\alpha,\beta;\gamma}$ and $W$ of~\cite[\S1.4]{Ka26} replace the basis by the columns of a matrix $G\in\mathrm{SL}(3,\Z)$, so that the coordinates are multiplied by $G^{-1}$ \cite[\S3]{Ka26}; $G^{-1}$ is the move $V(\alpha,\beta,\gamma)$, respectively $W$, of \S1.
Thus the coordinates $M(s)$ in~\cite{Ka26} give the frame $Ds$ with $D=G^{-1}$, and $M$ is admissible for $\xi$ \cite[Proposition~1.10]{Ka26} exactly when $Dx\ge0$.
In particular $m>101/20$, $m\ge10^6$ and $m>78$ are $\sin^2\alpha<400/10201$, $\sin^2\alpha\le10^{-12}$ and $\sin^2\alpha<1/6084$.
The non-totally-real cubic states of~\cite[Definition~1.2]{Ka26} correspond in this way, up to the two factors, to the frames $\fr(s)$ of sorted triples $s$ forming a $\Q$-basis of a cubic field of signature $(1,1)$.
Indeed, let $B\in \mathrm{SL}(3,\mathbb{Z})$ be as in~\cite[Definition~1.2]{Ka26}, with real eigenvalue $\lambda$, and put $K=\mathbb{Q}(\lambda)$. An eigenvector for $\lambda$ is a real multiple of some $u\in K^3$; the entries of $u$ are linearly independent over $\mathbb{Q}$, because the characteristic polynomial of $B$ is irreducible, and $\sigma_c(u)$ spans the eigenline of $\sigma_c(\lambda)$. After the changes of sign and order of Preliminary Stage 1 and multiplication by a positive integer, $u$ is a sorted positive $\mathbb{Z}$-basis of a lattice in $\mathcal{L}_{\mathrm{int}}(K)$.

\subsection*{Differences of definition}

\noindent\emph{Boundary.} \cite{Ka26} admits $x\ge y\ge z>0$ and admissibility with non-strict inequalities, $Dx\ge0$; an image with a zero coordinate stops its algorithm.
The rule of \S1 starts from a strictly sorted frame and selects in the window, where $Dx>0$ by (F1).
When the coordinates of $x$ are linearly independent over $\Q$, the inequalities of~\cite[Proposition~1.10]{Ka26} are strict \cite[Remark~1.11]{Ka26}, and the two windows coincide by (F1).

\noindent\emph{Tie-breaking.} Both rules order tied moves $V$ lexicographically by $(A,B,g)=(\alpha,\beta,\gamma)$.
\cite[Remark~1.13]{Ka26} puts $W$ after every $V$, whereas the tie rule of \S1 selects a tied $W$ over every tied $V$.

\noindent\emph{Isotropy filter.} \cite{Ka26} admits an isotropic image, where $\sin^2\alpha=1$ is maximal; the catalogue of \S1 removes it.
For the frame of a triple forming a $\Q$-basis of $K$, the filter removes nothing (Theorem~\ref{thm:noniso}).

\noindent\emph{Preliminary stages.} Preliminary Stage~1 of~\cite{Ka26} changes signs and order to reach $x\ge y\ge z>0$, and Preliminary Stage~2 applies Jacobi--Perron steps until the basis is separating, that is, until its non-negative orthant meets the plane of $\Re\nu$ and $\Im\nu$ only at~$0$.
The rule of \S1 sorts its input and requires positive coordinates, without any change of signs; it has no separating stage and no separation condition.

\noindent Thus, on the frame of a sorted positive $\Q$-basis of $K$, the main stage of~\cite{Ka26} and the rule of \S1 differ only by the tie order, the final ``transposition'' of~\cite[Definition~1.12]{Ka26} being read as the permutation that sorts the coordinates.

\subsection*{Strict growth of $\sin^2\alpha$ below $1/6084$}

\begin{corollary}[module above $78$]\label{cor:ka26-threshold}
Let $s=(x,a,c)$ be a frame with $x_1\ge x_2\ge x_3>0$ and $m(s)>78$.
Then some move $D$ of \S1, not the identity, satisfies
\[
 Dx\ge0\qquad\text{and}\qquad m(Ds)<m(s).
\]
In the language of~\cite{Ka26}: every state $s$ with $\sin^2\alpha(s)<1/6084$ has an admissible JP-transformation $M$ with $\sin^2\alpha(M(s))>\sin^2\alpha(s)$.
\end{corollary}

\begin{proof}
Put $\beta(m)=39/40+600/(4m^2-2m)$.
Since $4m^2-2m=2m(2m-1)$ increases for $m\ge1$, $\beta$ decreases on $[78,\infty)$, and $\beta(78)=39/40+10/403=16117/16120<1$.

\emph{Step 1 (sorted frames off the wall).} Assume here that $x_1>x_2>x_3>0$, $x_1-x_2\ne x_3$ and $m=m(s)\ge78$.
By (F2)(iii), $z=(x/x_3,P_xa+iP_xc)$ is an analytic state with $x/x_3=(p,q,1)$, $p>q>1$, $p-q\ne1$, $m(z)=m$, and $m_N(z)=m(Ns)$ for every move $N$.
As in the proof of Corollary~\ref{cor:contraction-module}, take the principal axis $\xi$ and the second axis $\eta$ of the covector of $z$; Theorem~\ref{thm:hand-coverage}, with $P=p$, $Q=q$ and $\zeta=\xi$, gives a strictly admissible move $D$, not the identity, with $\ph_D(\xi)\le39/40$ and $\Theta_D\le600$, hence $\ph_D(\eta)=\Theta_D-\ph_D(\xi)\le600$ by \eqref{eq:trace-sum}.
Then \eqref{x:finite} gives
\begin{equation}\label{eq:ka26-beta}
 m(Ds)=m_D(z)\le\beta(m)\,m<m .
\end{equation}
Moreover $D(x/x_3)>0$, so $Dx>0$.

\emph{Step 2 (approximation).} Let now $s$ be as in the statement.
By (F2)(i) we may assume $x_3=1$, so that $x=(p,q,1)$ with $p\ge q\ge1$.
For $j\ge1$ put $x^{(j)}=(p+2/j,\,q+1/j,\,1)$ and $s_j=(x^{(j)},a,c)$.
Then $p+2/j>q+1/j>1$, and $(p-q)+1/j\ne1$ for all large $j$.
As $j\to\infty$, $\det(x^{(j)},a,c)\to\det(x,a,c)\ne0$, and the module of \S1 is continuous where this determinant does not vanish; since $m(s)>78$, we get $m(s_j)>78$ for all large $j$.
This is where the strict inequality $m(s)>78$ is used.
For these $j$, Step~1 gives a move $D_j$, not the identity, with $D_jx^{(j)}>0$ and $m(D_js_j)\le\beta(m(s_j))\,m(s_j)$.

\emph{Step 3 (the moves $D_j$ are bounded).} If $D_j=V(A_j,B_j,g_j)$, the enumeration bounds after \eqref{x:admissible} give $A_j\le p+2$ and $B_j\le q+1$.
By \eqref{x:admissible} and the condition for $W$, $0<D_jx^{(j)}\le x^{(j)}$ coordinatewise, so $\norm{D_jx^{(j)}}\le\norm{x^{(j)}}$.
Put $\nu=a+ic$ and $c_j=x^{(j)}\times\nu$.
For a frame $(y,a',c')$ with $\nu'=a'+ic'$, the Hermitian norm satisfies $\norm{y\times\nu'}^2=\norm y^2(\norm{P_ya'}^2+\norm{P_yc'}^2)=2\,m(y,a',c')\,\norm y\,\lvert\det(y,a',c')\rvert$ (\S1).
Since $\det D_j=1$, $(D_jx^{(j)})\times(D_j\nu)=D_j^{-T}c_j$ and $\det(D_jx^{(j)},D_ja,D_jc)=\det(x^{(j)},a,c)$, hence
\begin{align*}
 \norm{D_j^{-T}c_j}^2&=2\,m(D_js_j)\,\norm{D_jx^{(j)}}\,\lvert\det(x^{(j)},a,c)\rvert\\
 &\le2\,m(s_j)\,\norm{x^{(j)}}\,\lvert\det(x^{(j)},a,c)\rvert ,
\end{align*}
which is bounded in $j$.
If $D_j=V(A_j,B_j,g_j)$, the second coordinate of $D_j^{-T}c_j$ is $c_{j,2}+g_jc_{j,1}$ by \eqref{x:matrices}.
Now $(x\times\nu)_1\ne0$: otherwise $x\times a$ and $x\times c$ would lie in $x^\perp\cap\{v_1=0\}$, a line since $x_3=1$, and $(x\times a)\times(x\times c)=\det(x,a,c)\,x$ would vanish.
Hence $\lvert c_{j,1}\rvert$ is bounded away from $0$ for large $j$, and $g_j$ is bounded.
The moves $D_j$ therefore range over a finite set.

\emph{Step 4 (limit).} Passing to a subsequence, $D_j=D$ for all $j$.
Letting $j\to\infty$ in $Dx^{(j)}>0$ gives $Dx\ge0$, and $D$ is not the identity.
Since $\det(Dx,Da,Dc)=\det(x,a,c)\ne0$, $Ds$ is a frame, $m(Ds_j)\to m(Ds)$ and $\beta(m(s_j))\,m(s_j)\to\beta(m(s))\,m(s)$; hence
\[
 m(Ds)\le\beta(m(s))\,m(s)<m(s).
\]
A coordinate of $Dx$ may vanish; $Ds$ is still a frame and its module is defined, but no step of the rule of \S1 is asserted at $Ds$.

\emph{Step 5 (language of~\cite{Ka26}).} By the dictionary, $D=G^{-1}$ for an admissible JP-transformation $M$, the coordinates $M(s)$ give the frame $Ds$, $m(s)>78$ is $\sin^2\alpha(s)<1/6084$, and $m(Ds)<m(s)$ is $\sin^2\alpha(M(s))>\sin^2\alpha(s)$.
\end{proof}

Problem 1 of \cite{Ka26} asks for a proof of \cite[Theorem~1.17]{Ka26} that does not use computers, and for the best constant. Corollary~\ref{cor:ka26-threshold} gives a written proof of that inequality for $\sin^2\alpha<1/6084$, where \cite{Ka26} has 400/10201. It says nothing on the best constant.

\subsection*{Tie order}

\begin{proposition}[tie order]\label{rem:ka26-tie-order}
Let $\prec'$ be a total order on the labels, fixed once and for all, and let $F'$ be the rule of \S1 with $\prec'$ in place of the tie rule.
Then Theorem~\ref{thm:merged-direct} holds for $F'$, with the same constants: (i)--(iv) hold for the runs $s_t=F'^{\,t}(s_0)$.
This applies to the order of~\cite[Remark~1.13]{Ka26}, which orders tied moves $V$ lexicographically by $(\alpha,\beta,\gamma)$ and puts $W$ after them.
\end{proposition}

\begin{proof}
The proof of Theorem~\ref{thm:merged-direct} uses the selection rule in two ways.
\emph{Minimality.} Step~2 of that proof and Lemma~\ref{lem:soft} use only that the selected move minimizes the module over the catalogue, which holds for $F'$.
\emph{Propagation.} Step~6 uses (F4), $F(\varepsilon s)=\varepsilon F(s)$ with the same label and permutation; (F4) is stated for any fixed order, so it holds for $\prec'$ and propagates the same decisions.
Steps~1, 3, 4, 5 and~7 do not involve the order.
Lemma~\ref{lem:A}(ii) holds for every move of the window, so $F'(\cS(L))\subseteq\cS(L)$ and $\delta(F'(s))=\delta(s)$.
The module cap of Step~3 rests only on the inequality of (i) and on Lemma~\ref{lem:soft}.
Theorem~\ref{thm:hdescent} applies to every transition by a move $V$ or $W$ under this cap, since it uses only the arrival state and the inverse matrices, and Theorem~\ref{thm:finiteness} does not involve the order.
Step~5 then gives the return up to a unit, and Step~6 its propagation.
No assumption is made that $F$ and $F'$ have the same runs.
In Step~8, (F4) likewise preserves labels and sorting permutations under multiplication by $\lambda\in K^\times$ with $\sigma_r(\lambda)>0$ and under conjugation of the complex embedding.
\end{proof}

Conjecture 3 of \cite{Ka26} states that Preliminary Stage 2 can be omitted. Theorem~\ref{thm:merged-direct} starts from every sorted positive basis and uses no such stage; by Proposition~\ref{rem:ka26-tie-order} it applies to the tie-breaking order of \cite{Ka26}.
In the language of~\cite{Ka26}, $s_{t+P}=\varepsilon s_t$ says that the states at times $t$ and $t+P$ coincide, since $\sigma_r(\varepsilon)>0$, $\sigma_c(\varepsilon)\neq 0$ and states are taken up to these two factors.

\subsection*{Examples}

\noindent Examples~1.22--1.25 of~\cite{Ka26}, replayed in exact arithmetic with the rule of \S1, give the ten printed transformations, the printed pre-periods and periods $(0,3)$, $(0,1)$, $(1,4)$ and $(0,1)$, the ten printed values of $\sin^2\alpha$, which agree with $1/m^2$ within $10^{-6}$, and the two printed characteristic polynomials for the changes of basis over a period; the only exact tie for the maximum, in Example~1.25, is between two moves $V$, and both tie orders break it in the same way.
This is a computation on four inputs; it is not a proof.

\section{Discussion}\label{sec:merged-discussion}
\subsection*{Uniformity in the field}
Theorem~\ref{thm:merged-direct} is a per-field theorem: its field-dependent constants are fixed after the field, the lattice and the initial basis.
The one-step contraction constants in Theorem~\ref{thm:merged-direct} are $\gamma=51/50$, the threshold $10^6$ and $\kappa=1$, independent of the field, the lattice and the state.
On the arithmetic side, $\delta_L$ is fixed only after the invariant integral lattice $L$, and in Corollary~\ref{cor:Lp}(b) the height bound $B$ depends on $\delta_L$.
No bound on $P$ or the height uniform over all fields is claimed.

\subsection*{Comparison with the periodicity conjecture}
The periodicity conjecture $\mathrm T^*$ is that of \cite[Conjecture~4.1]{Ta26a}.  This paper states two versions of it for a polynomial $f$ as in \S\ref{sec:merged-assembly}, $\mathrm T^*_{\rm proj}(f)$ and $\mathrm T^*_{\rm lit}(f)$, before Proposition~\ref{prop:T}.  In \cite{Ta26a} a run is declared periodic upon a certified return up to a unit \cite[\S2.4]{Ta26a}; with that notion the conjecture is read as $\mathrm T^*_{\rm proj}$, although its sentence taken alone also admits the reading $\mathrm T^*_{\rm lit}$.  Proposition~\ref{prop:T} gives $\mathrm T^*_{\rm proj}(f)$ for every such $f$: every trajectory returns up to a unit $\lambda$.  The remark following Proposition~\ref{prop:T} shows that the version with $\lambda=1$, $\mathrm T^*_{\rm lit}(f)$, fails for every such $f$, since $\sum_i\sigma_r(u_i)$ decreases strictly along every trajectory.

\subsection*{Periods and cycles}
One may ask which data should be fixed when comparing period lengths across fields. As stated in Section~\ref{sec:merged-introduction}, we make no claim about the canonical-cycle conjecture $\mathrm C^*$ \cite[Conjecture~4.2]{Ta26a}.
\section*{Note}
Various AI tools were used throughout the preparation of this paper.
The author alone is responsible for its content.
A statement marked \emph{proved} rests on its written proof.
\appendix
\section{Notation}\label{app:notation}
The table lists notation used in several sections and some symbols with more than one meaning, with the place where each listed meaning is defined; for local notation in \S\ref{sec:hand-coverage} and Appendix~\ref{app:hand-coverage}, see \S\ref{hc:0}.
\begingroup\small
\let\vss\vfil
\setlength{\tabcolsep}{3pt}
\begin{longtable}{@{}p{.20\linewidth}p{.52\linewidth}p{.24\linewidth}@{}}
\textbf{Symbol} & \textbf{Meaning} & \textbf{Where defined}\\\hline
\endhead
\raggedright $K$ & \raggedright cubic field of signature $(1,1)$ & \raggedright \S\ref{sec:merged-introduction} \tabularnewline
\raggedright $\sigma_r$, $\sigma_c$ & \raggedright the real embedding of $K$; one of its complex embeddings & \raggedright \S\ref{sec:merged-introduction} \tabularnewline
\raggedright $\OK$ & \raggedright ring of integers of $K$ & \raggedright \S\ref{sec:merged-introduction} \tabularnewline
\raggedright $\Lint(K)$ & \raggedright free subgroups $L\subseteq\OK$ of rank $3$ with $\Q L=K$ & \raggedright \S\ref{sec:merged-introduction} \tabularnewline
\raggedright $\cS(L)$ & \raggedright $\Z$-bases $(u_1,u_2,u_3)$ of $L$ with $x_1>x_2>x_3>0$ & \raggedright \S\ref{sec:merged-introduction} \tabularnewline
\raggedright $s$ & \raggedright a triple $(u_1,u_2,u_3)$ of elements of $K$, or a frame $(x,a,c)$ & \raggedright \S\ref{sec:merged-introduction} \tabularnewline
\raggedright $\fr(s)$ & \raggedright frame of a triple $s$ forming a $\Q$-basis of $K$ & \raggedright \S\ref{sec:merged-introduction} \tabularnewline
\raggedright $x$ & \raggedright real row of a frame; for a triple, $x_i=\sigma_r(u_i)$ & \raggedright \S\ref{sec:merged-introduction} \tabularnewline
\raggedright $m$ & \raggedright conformal module & \raggedright \S\ref{sec:merged-introduction} \tabularnewline
\raggedright $T$ & \raggedright $\|w\|^2$, where $w=P_xa+iP_xc$ & \raggedright \S\ref{sec:merged-introduction} \tabularnewline
\raggedright $P_y$ & \raggedright orthogonal projection onto $y^\perp$ & \raggedright \S\ref{sec:merged-introduction} \tabularnewline
\raggedright $D$ & \raggedright a move $V(A,B,g)$ or $W$ & \raggedright \S\ref{sec:merged-introduction} \tabularnewline
\raggedright $\cA(s)$ & \raggedright catalogue: the window minus the moves $D$ with $Ds$ isotropic & \raggedright \S\ref{sec:merged-introduction} \tabularnewline
\raggedright $\Pi(s)$, $\Pi_t$ & \raggedright permutation sorting $D(s)s$ decreasingly; $\Pi_t=\Pi(s_t)$ & \raggedright \S\ref{sec:merged-introduction} \tabularnewline
\raggedright $s_t$ & \raggedright frame or triple at time $t$ of a run, $s_t=F^t(s_0)$ & \raggedright \S\ref{sec:merged-introduction} \tabularnewline
\raggedright $P$ & \raggedright period of the augmented digit & \raggedright \S\ref{sec:merged-introduction} \tabularnewline
\raggedright $N$ & \raggedright in \S\ref{sec:merged-descent} and \S\ref{sec:merged-assembly}, $N(u)$ is the norm $N_{K/\Q}(u)$ & \raggedright \S\ref{sec:merged-descent} \tabularnewline
\raggedright $\gamma$ & \raggedright one-step contraction constant, $\gamma=51/50$; in Definition~\ref{hyp:core}, a constant $\gamma>1$ & \raggedright \S\ref{sec:merged-introduction}; Definition~\ref{hyp:core} \tabularnewline
\raggedright $\kappa$ & \raggedright step bound of Hypothesis (C$_\kappa$); $\kappa=1$ & \raggedright Definition~\ref{hyp:core}; \S\ref{sec:merged-introduction} \tabularnewline
\raggedright $H$ & \raggedright height of a triple, $H(s)=\max_i|N_{K/\Q}(u_i)|$; local uses elsewhere, among them: in (F5), the move $V(0,0,1)$ & \raggedright \S\ref{sec:merged-introduction}; \S\ref{sec:merged-invariants} \tabularnewline
\raggedright $E$ & \raggedright embedding matrix $E_{i\sigma}=\sigma(u_i)$ & \raggedright \S\ref{sec:merged-invariants} \tabularnewline
\raggedright $z$ & \raggedright analytic state $(x,w)$ & \raggedright \S\ref{sec:merged-invariants} \tabularnewline
\raggedright $\check D$ & \raggedright $D^{-T}$, for a move $D$ & \raggedright \S\ref{sec:merged-onestep} \tabularnewline
\raggedright (C$_\kappa$) & \raggedright core contraction & \raggedright Definition~\ref{hyp:core} \tabularnewline
\raggedright (F1)--(F5) & \raggedright window and positivity; invariances of the module; coordinate sum; equivariance; rebound of the head difference & \raggedright \S\ref{sec:merged-invariants} \tabularnewline
\end{longtable}
\endgroup
\section{The hand coverage, step by step}\label{app:hand-coverage}
\renewcommand{\thesubsubsection}{\thesection.\arabic{subsubsection}}\makeatletter\def\toclevel@subsubsection{2}\makeatother
\noindent This appendix gives the statements of the hand coverage of \S\ref{sec:hand-coverage} with their proofs, in the notation of \S\ref{hc:0}. The notation \(p=Q/P,\ q=1/Q\) is local to \S\ref{hc:5} and \S\ref{hc:7}. They serve the full coverage of \S\ref{hc:12}, which combines Statements B.1, B.3, B.6, B.5, B.7 and B.8; Statements B.2 and B.4 enter through the proofs of Statements B.7 and B.6.

\subsubsection{Dominance of the third coordinate}\label{hc:1}

\textbf{Statement B.1.} Set \(S=u_1^2+u_2^2>0\), \(T=u_3^2/S\), \(N_0=n_0^2\). The condition
\[
 {\cal D}:\qquad
 \frac{5/4+(4/9)T}{1+T}
 \le\gamma_0\sqrt{\frac49+\frac5{9N_0}}
\]
suffices to find a permitted triple with \(g=0\) and \((\Phi,\Theta)\le(\gamma_0,12)\). It holds whenever \(T\ge3\).

For a real number \(z>1\), the integer obtained by rounding \(z/3\) up is \(<z\). For \(1<z<3\), it equals 1. For \(z\ge3\), it is \(\le z/3+1<z\). Round \(P/3\), \(Q/3\) independently to their two neighboring integers with weights that preserve the mean. For rounding a number with fractional part \(\alpha\), the variance is \(\alpha(1-\alpha)\le1/4\). All outcomes satisfy \(H,\beta>0\). Orthogonality gives \(\mathbb E(u_3+a u_1+b u_2)=(2/3)u_3\), hence
\[
 \mathbb E J_D\le (5/4)S+(4/9)u_3^2,\qquad
 \|\mathbb E Dx\|/n_0=\sqrt{4/9+5/(9N_0)}.
\]
Under \({\cal D}\), \(\mathbb E J_D\le\gamma_0 L\|\mathbb E Dx\|/n_0\le\gamma_0 L\mathbb E(n_D)/n_0\). A term of positive weight has \(J_D\le\gamma_0 \rho L\). At the identity, \(J_D-\gamma_0 \rho L=(1-\gamma_0)L>0\). For \(T\ge3\), the left-hand side of \({\cal D}\) is at most \(31/48\), since it decreases with \(T\). And \(31/48 < (39/40)(2/3)=13/20\).
The triple so found is permitted: every supported pair has \(a<P\) and \(b<Q\), and \(\Phi_D\le\gamma_0<1\) excludes the zero triple.

For each term, \(|aQ-bP|<P+Q\) because the two rounding errors have magnitude \(<1\). For \(g=0\), completing the basis of \eqref{eq:trace-sum} by \(x/n_0\) gives \(n_0n_D\Theta=n_0^2\|D^{-T}\|_F^2-\|D^{-T}x\|^2\), with \(\|D^{-T}\|_F^2=3+a^2+b^2\) and \(D^{-T}x=(P,Q,1+aP+bQ)\). Expanding, \(n_0n_D\Theta=n_0^2+n_D^2+(aQ-bP)^2\), so \(\Theta<1+3n_0/n_D\), using \(n_D\le n_0\). The residuals \(H,\beta\) are at least \((P/2-1)_+,(Q/2-1)_+\). For \(z\le2\), \(z^2\le4<6\). For \(z>2\), \(13(z/2-1)^2+6-z^2=9z^2/4-13z+19>0\) by the discriminant \(-2\). Thus \(N_0\le13n_D^2\) and \(1+3\sqrt{13}<12\) since \(9\cdot13<11^2\).\hfill\(\square\)

\subsubsection{The residual point in a half-plane}\label{hc:2}

\textbf{Statement B.2.} If \(1<Q<50\), \(P/Q<128\), \(r\ge0\), \(t_r\ge0\), the following rounding choices define a residual \((r',t')\). The condition
\[
 {\cal E}:\qquad (1+r'^2+t'^2)^2\le\gamma_0^2(1+r^2+t_r^2)
\]
gives a permitted triple such that \(\Phi\le\gamma_0,\ \Theta\le323000\). In particular, \({\cal E}\) holds if \(r^2+t_r^2\ge13/3\). When \(Q<8,\ P/Q<25/6\), the trace bound drops to 294.

Take \(b=0\), \(g=\lfloor r\rfloor\), \(a=\operatorname{nint}(t_r)\), where \(\nint(t_r)=\lfloor t_r+1/2\rfloor\) since \(t_r\ge0\). Write \(r'=r-g\), \(t'=t_r-a\). If \(H=Qr'+t'\le0\), take \(a=\lfloor t_r\rfloor\) instead. In this case \(0\le r'\le1/(2Q)<1/2\), and the new \(t'\) is in \([0,1)\). If the new \(H=0\), both residuals equal 0. Then decrease \(g\) by one if \(g>0\), and otherwise decrease \(a\) by one. At least one of these digits was positive since \(a+Qg=P>Q\). The final residual is then \((1,0)\) or \((0,1)\). In every case, \(H>0\) and \(r'^2+t'^2\le5/4\). If \({\cal E}\) holds, the triple is nonzero, since at the identity one would need \(1+r^2+t_r^2\le\gamma_0^2<1\).

Cauchy--Schwarz gives \(P^2=(Qr+t_r)^2\le(Q^2+1)(r^2+t_r^2)\). Since \(n_D^2\ge Q^2+1\), we obtain
\[
 \Phi_D\le \frac{1+r'^2+t'^2}{\sqrt{1+r^2+t_r^2}}.
\]
The uniform bound \((9/4)^2/(1+13/3)=243/256 < (39/40)^2\) proves the stated inclusion. For the trace, here \(h=\rho\le1\), \(\xi=(g-aQ)/n_0\), with \(0\le a<P\), \(0\le g<P/Q\). Thus \(|\xi|\le Q\), \(1/h\le\sqrt{1+(P/Q)^2}\). The two stated upper bounds follow from \(1+129(1+50^2)=322630<323000\) and then from \(1+(9/2)(1+8^2)=587/2<294\).
We have \(\sqrt{1+128^2}<129\), since \(1+128^2=16385<16641=129^2\).
We have \(\sqrt{1+(25/6)^2}<9/2\), since \(1+(25/6)^2=661/36<81/4=(9/2)^2\).\hfill\(\square\)

\subsubsection{Five site bands when \texorpdfstring{\(Q\ge8\)}{Q \textge{} 8}}\label{hc:4}

\textbf{Statement B.3.} If \(Q\ge8\), the five moves in the table cover all directions with \(\Phi\le\gamma_0,\ \Theta\le9\), for any \(P/Q>1\) and on either side of the wall. The two Top rows use the same move.

Set \(R=P/Q\), \(A=Q^2+1\), \(B=(Q-1)^2+1\),
\[
 \begin{gathered}
 g=\max(1,\lfloor R/2\rfloor),\quad
 a_L=\max(1,\lfloor 3R/4\rfloor),\\
 b_U=\operatorname{nint}(Q/2),\quad a_U=\operatorname{nint}(b_U R),\quad f=1-b_U/Q .
 \end{gathered}
\]

\begin{center}
\small
\renewcommand{\arraystretch}{1.12}
\begin{tabular}{@{}llll@{}}
\toprule
Move & Band of \(s\) & Bounds on \(\xi\) & Bounds on \(h\) \\
\midrule
Descent \(V(0,0,g)\) & \([-2/5,2/3]\) & \([0,1/11]\) & \([1/2,81/100]\) \\
Left \(V(a_L,0,0)\) & \([-11/2,-2/5]\) & \([-3/4,-7/20]\) & \([29/32,1]\) \\
Lower right \(V(0,1,g)\) & \([2/3,3/2]\) & \([7/10,5/4]\) & \([1/2,13/12]\) \\
Right \(V(0,1,0)\) & \([3/2,11/2]\) & \([7/10,9/8]\) & \([1,13/10]\) \\
Top \(V(a_U,b_U,0)\), \(f\ge1/2\) & \(|s|\ge11/2\) or \(\infty\) & \([-11/10,11/10]\) & \([38/25,8/3]\) \\
Top \(V(a_U,b_U,0)\), \(f\le1/2\) & same & \([-34/25,34/25]\) & \([41/25,8/3]\) \\
\bottomrule
\end{tabular}
\end{center}

\textbf{Descent.} \(g<R\) and \(\xi=g/n_0\). If \(R<2\), \(g=1\), \(H=P-Q\in(0,Q)\). Then \(n_0^2\le3n_D^2\) by \((Q+H)^2\le2Q^2+2H^2\), and \(2n_D^2-n_0^2=1-H(2Q-H)\le1\). Since \(n_0^2>129\), these two bounds give \(1/2\le h=n_D/n_0\le81/100\). We have \(\xi<1/11\) since \(n_0>8\sqrt2>11\). If \(R\ge2\), \(\lfloor R/2\rfloor\in[R/4,R/2]\). We have \(H/P\in[1/2,3/4]\), \(\xi\le1/(2Q)\), and \(A/P^2\le65/256\). The map \(d\mapsto(d+9/16)/(1+d)\) is increasing, so \(h^2\le209/321<(81/100)^2\), and \(h\ge H/P\ge1/2\).
For \(R<2\), we have \(h^2\ge1/3>1/4\) and \(h^2\le1/2+1/(2n_0^2)<65/129<6561/10000=(81/100)^2\).

\textbf{Left.} \(a_L<P\), \(h=n_D/n_0\le1\) and \(-\xi=a_L Q/n_0\le3/4\), since the floor is \(\le3R/4\), and in the case \(a_L=1\), \(Q/n_0<1/\sqrt2\). With \(R<4(a_L+1)/3\), we obtain
\[
 (n_0/(a_LQ))^2<(8/3)^2+65/64=4681/576<(20/7)^2 .
\]
By projection in the direction of \(x\), \(h\ge1-a_LP/n_0^2\). When \(a_L\le3R/4\), the loss is at most \(3/(4Q)\). When \(a_L=1\), \(P/n_0^2\le1/(2Q)\) follows from \(P^2+Q^2\ge2PQ\). Thus \(h\ge29/32\).

\textbf{Right.} \(H=P\), \(\beta=Q-1>0\). Subtracting the abscissas of the sites gives \(\xi=(P/n_0)(1+(Q-3)/B)\). Since \(0<(Q-3)/B<1/Q\) (because \(B-Q(Q-3)=Q+2>0\)), and \(P/n_0\ge1/\sqrt{2+1/64}>7/10\), we obtain the printed interval. The height \(h=(A/B)\sqrt{(P^2+B)/(P^2+A)}\) is between 1 and \(A/B\). And \(13B-10A=(Q-8)(3(Q-8)+22)\ge0\).

\textbf{Lower right.} Permission follows from \(g<R\), so \(H=P-g(Q-1)>0\). The shift \(\xi\) from the Right move increases by \(gA/(Bn_0)\), since \(\Re\tau_D=P(Q-1)/B+g/B\). By Descent and Right, this term is \(\le13/110\), and \(9/8+13/110<5/4\). If \(R<2\), the new \(n_D/n_0\) is at least \((1-1/Q)/\sqrt3\ge7/(8\sqrt3)>1/2\), by comparing the three components with those of Descent. If \(R\ge2\), each is at least half the corresponding component in \(x\). In both cases \(h\ge n_D/n_0\ge1/2\). For the upper bound, if \(R<2\) we have \(H/P\le1-(1/2)(7/8)=9/16\) and \(A/P^2<65/64\). If \(R\ge2\), \(H/P\le1-(1/4)(7/8)=25/32\) and \(A/P^2\le65/256\). Bounding \((n_D/n_0)^2\) above by \(((H/P)^2+A/P^2)/(1+A/P^2)\) gives \(341/516\) and \(885/1284\), respectively, both \(<(5/6)^2\). Thus \(h\le(13/10)(5/6)=13/12\).

\textbf{Top.} \(7/16\le f\le9/16\), \(\beta=fQ>0\) and \(H=fP+\varepsilon\), \(|\varepsilon|\le1/2\), hence \(H>0\). Set \(B_U=1+\beta^2\). Subtracting the abscissas of the sites gives
\[
 n_0\xi=\frac{A\varepsilon\beta-PQ(1-f^2)}{B_U},\qquad
 h=\frac{n_D}{f n_0}\frac{f^2 A}{B_U}\frac1f .
\]
The first identity and \(n_0>\sqrt2 Q\) give
\[
 |\xi|\le\frac{1+Q^{-2}}{2 f\sqrt2}+\frac{1/f^2-1}{Q}.
\]
For \(f\ge1/2\), the right-hand side is \(\le(65/64)(17/24)+3/8<11/10\), using \(\sqrt2>24/17\). For \(f\le1/2\), it is \(\le(65/56)(5/7)+207/392<34/25\). Projecting \(Dx\) onto \(x\) gives \(n_D/n_0\ge f-1/(2n_0)\), since \(Dx=f x+(\varepsilon,0,1-f)\). And
\[
 \frac{\beta^2}{1+\beta^2}\le\frac{f^2 A}{B_U}\le1 .
\]
{\emergencystretch=3em If \(f\ge1/2\), \(\beta\ge4\) and \(1/(2f n_0)<1/(8\sqrt2)<9/100\). Thus \(h\ge(91/100)(16/17)(16/9)>38/25\). If \(f\le1/2\), \(\beta\ge7/2\) and \(1/(2f n_0)<1/(7\sqrt2)<1/9\), so \(h\ge(8/9)(49/53)2>41/25\). For the upper bound, \(\|Dx-fx\|\le\sqrt{145}/16<13/16\), \(f n_0>49/10\), so \(n_D/(fn_0)<7/6\) and \(h\le(7/6)(16/7)=8/3\).\par}

\textbf{Signs on the bands.} For given \(s,h,\xi\), it suffices that \(F=(s-\xi)^2+h^2-\gamma_0 h(1+s^2)\le0\). With \(s\) fixed, \(F\) is convex in \(h\) and in \(\xi\). On Descent, it is convex in \(s\) since \(\gamma_0 h<1\). On the other three finite bands, make \(s,\xi\) positive by taking their opposites for Left. When \(\gamma_0 h\le1\), the maximum in \(s\) is at an endpoint. When \(\gamma_0 h>1\), \(F\) decreases since \(2(1-\gamma_0 h)s-2\xi<0\). For Top, \(z=|s|\) and \(c=\max|\xi|\), the upper bound on \(F\) given by \((z+c)^2+h^2-\gamma_0 h(1+z^2)\) decreases for \(z\ge11/2\). Indeed, \((\gamma_0 h-1)(11/2)>c\) at each of the two lower heights \(38/25\) and \(41/25\). At infinity \(1/h\le25/38<\gamma_0\).
For Descent, \(\gamma_0(81/100)=3159/4000<1\).
For Top, \((\gamma_0(38/25)-1)(11/2)=2651/1000>11/10\) and \((\gamma_0(41/25)-1)(11/2)=6589/2000>34/25\).

The table prints the two differences \(\gamma_0 h(1+s^2)-d^2-h^2\) at the two heights of each row, with \(d\) the greatest horizontal distance at the endpoint in question. Each sign is recovered by substituting \(s,d,h\) in this expression.

\begin{center}
\footnotesize
\setlength{\tabcolsep}{3pt}
\renewcommand{\arraystretch}{1.12}
\begin{tabular}{@{}lrrrr@{}}
\toprule
Band & \(s\) (absolute value for Left) & \(d\) & Difference at \(h_{\min}\) & Difference at \(h_{\max}\) \\
\midrule
Descent & \(-2/5\) & \(27/55\) & \(18031/242000\) & \(230121/12100000\) \\
Descent & \(2/3\) & \(2/3\) & \(7/720\) & \(7237/180000\) \\
Left & \(2/5\) & \(7/20\) & \(10391/128000\) & \(17/2000\) \\
Left & \(11/2\) & \(103/20\) & \(3437/12800\) & \(2357/800\) \\
Lower right & \(2/3\) & \(7/12\) & \(41/360\) & \(17/1440\) \\
Lower right & \(3/2\) & \(4/5\) & \(1111/1600\) & \(46633/28800\) \\
Right & \(3/2\) & \(4/5\) & \(1223/800\) & \(2863/1600\) \\
Right & \(11/2\) & \(24/5\) & \(5143/800\) & \(23807/1600\) \\
Top, \(f\ge1/2\) & \(11/2\) & \(33/5\) & \(4421/10000\) & \(27521/900\) \\
Top, \(f\le1/2\) & \(11/2\) & \(343/50\) & \(4391/20000\) & \(152321/5625\) \\
\bottomrule
\end{tabular}
\end{center}

In all bands, \(|\xi|\le34/25\), \(1/2\le h\le8/3\). Thus \(\Theta\le8/3+2(1+(34/25)^2)<9\).\hfill\(\square\)

\subsubsection{Perturbed similarity and coupled rounding for \texorpdfstring{\(Q/P\le6/25\)}{Q/P \textle{} 6/25}}\label{hc:5}

\textbf{Statement B.4.} For \(p=Q/P\le6/25\), every direction has a permitted \(V(a,b,g)\) with \(\Phi\le\gamma_0\), \(\Theta\le2880\).

\textbf{Real similarity.} Set \(q=1/Q\), \(b=\operatorname{nint}(Q/2)\), \(f=1-bq\). Then \(0<f<1\), \(bq\ge1/3\), \(f\ge(1-q)/2\). Indeed, \(b=1<Q\) for \(1<Q<3\), and \(b\le(Q+1)/2<Q\) beyond that, while \(b\ge(Q-1)/2\) for \(Q\ge3\). Write \(X=(1,p,pq)\), \({\bf n}=(1,q)\), \(R=1+q^2\), \({\bf m}={\bf n}/\sqrt R\). For \(\zeta=(-p(v+qw),v,w)\) and \(y=(v,w)\) normalized by \(\|y\|=1\), the last two output components are given by
\[
 T(c,d)y,\qquad T(c,d)=
 \begin{pmatrix}1&0\\ b&1\end{pmatrix}-\binom{c}{d}{\bf n}^{\top},
 \qquad (c,d)=(gp,ap).
\]
At the real center \((c_0,d_0)=(bq,b)/R\), \(T_0=T(c_0,d_0)\) has rows \((1-c_0,-q c_0)\), \((q c_0,1-c_0)\), so it is a similarity with ratio \(\ell=\sqrt{(q^2+f^2)/R}\le1\). With \(\lambda=4/9\), set
\[
 {\bf s}=2({\bf m}\cdot y)y-{\bf m},\quad k=({\bf m}\cdot y)^2,\quad
 (c_*,d_*)^\top=(c_0,d_0)^\top+\frac{\lambda}{\sqrt R}T_0{\bf s}.
\]
We have \(\|{\bf s}\|=1\). The two new real digits are positive, since \(d_0\ge c_0\) and
\(c_0/(\ell/\sqrt R)=bq/\sqrt{q^2+f^2}\ge1/\sqrt5>4/9\).
For \(q\le1/3\), this follows from \(bq\ge1/3,\ f\le2/3\). For \(q>1/3\), we have \(b=1,\ f=1-q<2q\). The target mean matrix is
\[
 T_*=T_0(I-\lambda{\bf s}{\bf m}^\top),\qquad
 \Delta=1+\lambda-2\lambda k,\qquad
 H_*/P=\det T_*=\ell^2\Delta .
\]
The last equality follows from \(\det T(c,d)=1-dq-cf\) and \(\det(I-\lambda{\bf s}{\bf m}^\top)=1-\lambda{\bf m}\cdot{\bf s}\). Also, \(\|T_*y\|^2=\ell^2(\Delta-\lambda+\lambda^2 k)\), by \({\bf s}\cdot y={\bf m}\cdot y\).

\textbf{Permission after rounding.} Round \(c_*,d_*\) to multiples of \(p\) with their marginal probabilities that give the exact means. If the fractional parts of \(c_*/p,d_*/p\) are \(\alpha,\beta\), round the first up for \(U<\alpha\) and the second up for \(U>1-\beta\), with \(U\) uniform on \([0,1]\). Simultaneous upward rounding has positive weight only if \(\alpha+\beta>1\). The loss in \(H/P=1-dq-cf\) relative to its mean is at most \(p\max(q,f)\) for a single upward rounding. For two upward roundings it is \(p[f(1-\alpha)+q(1-\beta)]\le p\max(q,f)\). For two downward roundings the loss is nonpositive.

The bound used for the permission margin is
\[
 \frac{\ell^2}{\max(q,f)} \ge \frac9{20}.
\]
If \(f\ge q\) and \(q\le1/3\), the expression \(f+q^2/f\) increases for \(f\ge q\), and \(f\ge(1-q)/2\ge q\). Using this bound for \(f\), the required sign reduces to \(1-11q+41q^2+9q^3>0\), since \(121<4\cdot41\). If \(f\ge q\ge1/3\), the quotient is \(\ge2q/(1+q^2)\ge3/5\). If \(q\ge f\), then \(q\ge1/3\). For \(q\in[1/3,1/2]\) the numerator \(q+f^2/q\) is \(\ge5q/4-1/2+1/(4q)\ge(\sqrt5-1)/2>3/5\), and the denominator \(1+q^2\le5/4\). For \(q\in[1/2,2/3]\), \(b=1\), so the numerator is \(2q-2+1/q\ge2\sqrt2-2>4/5\), and \(1+q^2\le13/9\). For \(q\ge2/3\), retain \(q/(1+q^2)\ge6/13>9/20\).

If \(q<1/3\), then \(f\ge(1-q)/2>(1-1/3)/2=1/3\). In every case, \(\max(q,f)\ge1/3\).

Thus every pair of positive weight satisfies
\[
 H/P\ge \bigl[(5/9)(9/20)-6/25\bigr]\max(q,f)
 \ge (1/100)(1/3)=1/300.
\]
The digits are nonnegative and \(b\ge1\). All moves of positive weight are permitted.

\textbf{Mean contraction inequality.} Set \(z=p^2 R/\ell^2\) and \(C=(1-\lambda)^2=25/81\). The variance of each of \(c,d\) is \(\le p^2/4\). Even if their roundings are dependent, the two errors affect different coordinates and yield no cross product in the squared norm. With \(Y=Dx/P\), we obtain
\[
 \begin{split}
 \mathbb E J_D &\le \ell^2\bigl[\Delta-\lambda+(\lambda^2+3z/2) k\bigr],\\
 \|\mathbb E Y\| &=\ell^2\sqrt{\Delta^2+z},\qquad
 L=1+p^2R k,\qquad \|X\|=\sqrt{1+p^2R}.
 \end{split}
\]
On this line \(J_D\) is computed for unit \(y\), without a factor of \(P\). The term \(3z/2\) includes \(p^2 R k\) for the first component of the covector and at most \(p^2 R k/2\) for the two variances.

Cauchy--Schwarz applied to \((\Delta,\sqrt z)\) and \((1-\lambda,\sqrt z)\) gives
\[
 \sqrt{\Delta^2+z}\ge\frac{(1-\lambda)\Delta+z}{\sqrt{C+z}} .
\]
Compare \(\mathbb E J_D/\ell^2\) with \(\gamma_0 L/\|X\|\) times this last expression. The upper bound on the left is affine in \(k\). The lower bound on the right is concave in \(k\), as the product of a decreasing affine function and an increasing affine function with a positive constant factor. It suffices to check \(k=0,1\).

{\emergencystretch=3em For \(k=0\), the upper bound on the left equals 1. The quotient \((1-\lambda^2+z)/\sqrt{C+z}\) is at least \(2\sqrt{1-\lambda^2-C}=4\sqrt{10}/9>4/3\), by the sum \(t+a/t\) with \(t=\sqrt{C+z}\). And \(\|X\|\le1+p^2\le661/625\), hence \((39/40)(625/661)(4/3)>1\).\par}

For \(k=1\), it remains to show
\[
 \frac{(C+3z/2)^2}{(C+z)(1+p^2R)}\le\gamma_0^2.
\]
Set \(B=28/5\). We have \(R/\ell^2\le B\). Using \(f\ge(1-q)/2\), the sign for this bound reduces to \(2-14q+25q^2-5q^4\ge0\). On \([0,3/10]\), we bound below by \(2-14q+(491/20)q^2>0\), with discriminant \(-2/5\). On \([3/10,1]\), the derivative of the quartic is concave and positive at its endpoints, \(23/50\) and 16, so the quartic increases there.

For \(t=p^2\), the left-hand side is thus at most \((C+3Bt/2)^2/((C+Bt)(1+t))\), since \(R\ge1\) and \((C+3z/2)^2/(C+z)\) increases in \(z\ge0\). This upper bound increases in \(t\ge0\). Setting \(A=3B/2\), the sign of its derivative is that of
\(C(2A-B-C)+[A(C+B)-2BC]t\).
The coefficients \(C(2A-B-C)=22055/6561\) and \(A(C+B)-2BC=93506/2025\) are positive.
At \(t=36/625\), \(Bt=1008/3125\).
We have \(C+3Bt/2=200597/253125<793/1000\), \(C+Bt=159773/253125>63/100\) and \(1+t=661/625>19/18\).
Thus
\[
 (793/1000)^2 < (39/40)^2(133/200),\qquad
 (63/100)(19/18)=133/200.
\]
This proves both signs, so \(\mathbb E J_D\le\gamma_0 L\|\mathbb E Y\|/\|X\|\). The triangle inequality gives the existence of a term in the support with \(\Phi\le\gamma_0\).

\textbf{Trace.} Each column of \(T_*\) has length \(\le\ell(1+\lambda)\le13/9\). Rounding changes a column by a length of at most \(2p\), since the two errors each have magnitude \(\le p\) and \(\|{\bf n}\|\le\sqrt2\). Thus the two columns of \(T\) have length \(<2\).
Write \(E\) for the \(3\times2\) matrix of \(y\mapsto D^{-T}\zeta\) (first row \(-p\,{\bf n}^\top\), last two rows \(T(c,d)\)), \(A=E^\top E\), and \(G=I+p^2{\bf n}{\bf n}^\top\) for the Gram matrix of \(y\mapsto\zeta\); then \(\rho\,\Theta_D=\operatorname{tr}(G^{-1}A)\).
The first row of the covector matrix has squared norm \(p^2R<1\), so \(\operatorname{tr}A<9\). Since \(G\succeq I\), \(\operatorname{tr}(G^{-1}A)\le\operatorname{tr} A\). Finally \(\rho\ge (1/300)/(661/625)>1/320\), which gives \(\Theta<2880\).\hfill\(\square\)

\subsubsection{Six gain cones for fixed moves}\label{hc:6}

\textbf{Statement B.5.} On the cone of each row, the indicated move satisfies \(\Phi\le39/40,\ \Theta\le10\) on the permitted side. Furthermore, the union of these cones and the condition \({\cal D}\) of Statement B.1 covers all directions \(u_1u_2\ge0\).

In the table, the cone is \(\Delta_D\ge c_D L\). Compute \(\Delta_D=L-J_D\) by subtracting the modified squares in the formulas of \S\ref{hc:0}. The six moves have \(\|D^{-T}\|_F^2=4,4,4,5,5,5\) in the order of the table. The first three are always permitted, as is \(V(1,1,0)\), since \(P>Q>1\).
We call \(\Delta_D\) the gain of \(D\), \(\Delta_D/L\) its relative gain, \(c_DL\) its threshold.

\begin{center}
\footnotesize
\setlength{\tabcolsep}{2pt}
\renewcommand{\arraystretch}{1.12}
\begin{tabular}{@{}lllrrr@{}}
\toprule
Move \(D\) & \shortstack[l]{Additional\\permission} & \(\Delta_D\) & \(c_D\) & \shortstack[r]{Lower bound\\on \(\rho^2\)} & \shortstack[r]{Upper bound\\on \(\Phi^2\)} \\
\midrule
\(V(0,0,1)\) & none & \(-2u_1u_2-u_1^2\) & \(2/5\) & \(64/169\) & \((39/40)^2\) \\
\(V(0,1,0)\) & none & \(-2u_2u_3-u_2^2\) & \(1/4\) & \(5/8\) & \(9/10\) \\
\(V(1,0,0)\) & none & \(-2u_1u_3-u_1^2\) & \(1/3\) & \(1/2\) & \(8/9\) \\
\(V(1,1,0)\) & none & \(-2u_3(u_1+u_2)-(u_1+u_2)^2\) & \(1/2\) & \(4/15\) & \(15/16\) \\
\(V(1,0,1)\) & \(P-Q>1\) & \(-2u_1(u_2+u_3)-2u_1^2\) & \(1/2\) & \(4/15\) & \(15/16\) \\
\(W\) & \(0<P-Q<1\) & \(-2u_1(u_2+u_3)-u_1^2-u_3^2\) & \(7/15\) & \(3/10\) & \(128/135\) \\
\bottomrule
\end{tabular}
\end{center}

To check the lower bounds, multiply each inequality \(\rho^2\ge l/m\) by \(mn_0^2\). The resulting expressions have the following signs.

\begin{enumerate}
\item For \(V(0,0,1)\), \(105P^2-338PQ+274Q^2+105>0\), by \(105\cdot274-169^2=209>0\).
\item For \(V(0,1,0)\), \(3P^2+3Q^2-16Q+11\ge6Q^2-16Q+11>0\), with discriminant \(256-264<0\).
\item For \(V(1,0,0)\), \((P-2)^2+Q^2-1>0\).
\item For \(V(1,1,0)\), \(11(P-15/11)^2+11(Q-15/11)^2+1/11>0\).
\item For \(V(1,0,1)\), set \(d=Q+1,\ A=Q^2+1\). The expression is \(11(P-15d/11)^2+11A-60d^2/11>0\), by \(d^2\le2A\).
\item For \(W\) with \(\delta=P-Q\), the expression is \(4Q^2-6Q\delta+17\delta^2-20\delta+7\). It increases in \(Q\ge1\) since \(8Q-6\delta>0\). At \(Q=1\) it is \(17\delta^2-26\delta+11>0\), with discriminant \(676-748<0\).
\end{enumerate}

The upper bound on \(\Phi^2\) for each row is \((1-c_D)^2\) divided by the lower bound on \(\rho^2\). All are \(\le(39/40)^2\) by multiplication of the printed integers. All lower bounds on \(\rho^2\) exceed \(1/4\), hence \(\|D^{-T}\|_F^2/\rho\le10\).

If \(u_1u_2\ge0\), change the common sign to take \(u_1,u_2\ge0\). Set \(z_0=u_1+u_2>0\), \(k_0=(P u_1+Q u_2)/z_0\in[Q,P]\), so \(u_3=-k_0 z_0\). When \(1\le k_0\le3\), the fourth row has
\[
 \Delta_D=(2k_0-1)z_0^2 \ge \tfrac12(1+k_0^2)z_0^2\ge L/2
\]
since \((k_0-1)(3-k_0)\ge0\) and \(u_1^2+u_2^2\le z_0^2\). If \(k_0>3\), then \(u_3^2>9S\) and the uniform condition of \S\ref{hc:1} applies. The direction \(r=\infty\) is included, since \(u_1=0\).
Every direction \(\zeta(r)\) with \(r\le0\) is included as well, since there \(u_1u_2=-r\ge0\).\hfill\(\square\)

\subsubsection{Choosing the similarity according to \texorpdfstring{\(Q\)}{Q}}\label{hc:7}

\textbf{Statement B.6.} Let \(p=Q/P\). For \(2\le Q\le8,\ p\le1/3\), as well as for \(1<Q<2,\ p\le7/24\), every direction has a permitted triple with \(\Phi\le39/40\), \(\Theta\le450\).

At \(q=1/2\) use row 5 of the table below. Keep the formulas of \S\ref{hc:5} with the following \(b\) and \(\lambda\). The bounds \(B,R_-\) mean \(R/\ell^2\le B\), \(1+q^2\ge R_-\). Column \(c\) bounds the square of \(bq/\sqrt{q^2+f^2}\) from below and is compared with \(\lambda^2\).

\begin{center}
\small
\renewcommand{\arraystretch}{1.12}
\begin{tabular}{@{}lrrrrrr@{}}
\toprule
\(q\) & \(p_{\max}\) & \(b\) & \(\lambda\) & \(B\) & \(R_-\) & \(c>\lambda^2\) \\
\midrule
\([1/8,1/6]\) & \(1/3\) & 2 & \(8/25\) & \(1369/612\) & 1 & \(4/37\) \\
\([1/6,1/5]\) & \(1/3\) & 1 & \(3/16\) & \(676/425\) & 1 & \(1/26\) \\
\([1/5,1/4]\) & \(1/3\) & 1 & \(6/25\) & \(289/160\) & 1 & \(1/17\) \\
\([1/4,3/8]\) & \(1/3\) & 1 & \(5/16\) & \(5329/2176\) & 1 & \(1/10\) \\
\([3/8,1/2]\) & \(1/3\) & 1 & \(1/2\) & \(25/8\) & 1 & \(9/34\) \\
\([1/2,2/3]\) & \(7/24\) & 1 & \(5/12\) & \(169/45\) & 1 & \(1/2\) \\
\([2/3,1)\) & \(7/24\) & 1 & \(5/12\) & 4 & \(13/9\) & \(4/5\) \\
\bottomrule
\end{tabular}
\end{center}

\begin{itemize}
\item Row 1. \(c=4/37>\lambda^2=64/625\).
\item Row 2. \(c=1/26>\lambda^2=9/256\).
\item Row 3. \(c=1/17>\lambda^2=36/625\).
\item Row 4. \(c=1/10>\lambda^2=25/256\).
\item Row 5. \(c=9/34>\lambda^2=1/4\).
\item Row 6. \(c=1/2>\lambda^2=25/144\).
\item Row 7. \(c=4/5>\lambda^2=25/144\).
\end{itemize}

\textbf{Permission.} In the table \(1\le b<Q\). For fixed \(b\), \(b/\sqrt{1+(1/q-b)^2}\) increases with \(q<1/b\), hence column \(c\) at the left endpoint and the positivity of \((c_*,d_*)\). With \(b=2\) we have \(f\ge2/3>q\), and \(\ell^2/f\ge f\) since \(f+q^2/f\ge f(1+q^2)\). For \(b=1\) and \(q\le1/2\), we have \(\ell^2/f>2/3\). The sign is
\(3(q^2+f^2)-2f(1+q^2)=(1-2q)^2+2q^3>0\).
For \(b=1,\ q\ge1/2\) we have \(\ell^2/q>1/2\), by
\(2(q^2+f^2)-q(1+q^2)=(1-q)^2(2-q)>0\).
Therefore in each row \((1-\lambda)\ell^2/\max(q,f)>p_{\max}\). For \(b=2\) the lower bound \(34/75\) suffices. The coupled rounding errors cost at most \(p\max(q,f)\), as in \S\ref{hc:5}, which gives \(H>0\) for each pair of positive weight, including when \(p=p_{\max}\).
In the order of the table, the products of \(1-\lambda\) with the lower bounds on \(\ell^2/\max(q,f)\) are \(34/75,\ 13/24,\ 38/75,\ 11/24,\ 1/3,\ 7/24,\ 7/24\). The lower bound is strict in rows 2 to 7.

\textbf{Contraction.} With \(b=1\), the ratio \((1+q^2)^2/(1-2q+2q^2)\) increases on \([0,1]\). Its derivative has the sign of \(2(1-q)^2(1+2q)\). Its values at the right endpoints give the bounds \(B\). With \(b=2\), \(q^2+f^2=1-4q+5q^2\) decreases up to \(1/6\) and there equals \(17/36\), while \(1+q^2\le37/36\). This gives \(B=1369/612\).

The concavity argument in \(k\) from \S\ref{hc:5} still applies. At the endpoint \(k=0\), the quotient \((1-\lambda^2+z)/\sqrt{(1-\lambda)^2+z}\) is at least \(1+\lambda\) if \(\lambda\le1/3\), since its derivative has the sign of \(z+(1-\lambda)(1-3\lambda)\ge0\). For \(\lambda=5/12\) or \(1/2\), it is at least \(2\sqrt{2\lambda(1-\lambda)}\ge2\sqrt{35/72}>19/16\). Thus the lower bound \(19/16\) is always available, and \((39/40)(9/10)(19/16)>1\), since \(\|X\|\le1+p^2\le10/9\).

At the endpoint \(k=1\), set \(C=(1-\lambda)^2,\ t=p^2,\ A=3B/2\). The upper bound is \((C+A t)^2/((C+Bt)(1+R_- t))\). It increases since the sign of its derivative is that of
\[
 C(2B-C R_-)+(B/2)(3B-C R_-)\,t>0.
\]
Here \(B\ge3/2\), \(C\le1\) and \(R_-\le13/9\). For the calculation at the end of the row, \(t=p_{\max}^2\). The integers \(U,V,W\) satisfy \(C+A t\le U/1000,\ C+B t\ge V/1000,\ 1+R_-t\ge W/1000\), by substituting the printed \(p_{\max},\lambda,B,R_-\). The last column gives the sign showing \(U^2/(VW)<19/20<(39/40)^2\).

\begin{center}
\small
\renewcommand{\arraystretch}{1.12}
\begin{tabular}{@{}rrrrr@{}}
\toprule
Row & \(U\) & \(V\) & \(W\) & \(19VW-20U^2\) \\
\midrule
1 & 840 & 710 & 1110 & 861900 \\
2 & 930 & 830 & 1110 & 206700 \\
3 & 880 & 770 & 1110 & 751300 \\
4 & 881 & 744 & 1111 & 181876 \\
5 & 780 & 590 & 1110 & 275100 \\
6 & 820 & 659 & 1085 & 137285 \\
7 & 851 & 680 & 1122 & 12220 \\
\bottomrule
\end{tabular}
\end{center}

\begin{itemize}
\item Row 1. \(C+At=1916833/2295000\le 840/1000\).
\item Row 1. \(C+Bt=2447437/3442500\ge 710/1000\).
\item Row 1. \(1+R_-t=10/9\ge 1110/1000\).
\item Row 2. \(C+At=302003/326400\le 930/1000\).
\item Row 2. \(C+Bt=819481/979200\ge 830/1000\).
\item Row 2. \(1+R_-t=10/9\ge 1110/1000\).
\item Row 3. \(C+At=105437/120000\le 880/1000\).
\item Row 3. \(C+Bt=140093/180000\ge 770/1000\).
\item Row 3. \(1+R_-t=10/9\ge 1110/1000\).
\item Row 4. \(C+At=2875/3264\le 881/1000\).
\item Row 4. \(C+Bt=29171/39168\ge 744/1000\).
\item Row 4. \(1+R_-t=10/9\ge 1111/1000\).
\item Row 5. \(C+At=37/48\le 780/1000\).
\item Row 5. \(C+Bt=43/72\ge 590/1000\).
\item Row 5. \(1+R_-t=10/9\ge 1110/1000\).
\item Row 6. \(C+At=14161/17280\le 820/1000\).
\item Row 6. \(C+Bt=17101/25920\ge 659/1000\).
\item Row 6. \(1+R_-t=625/576\ge 1085/1000\).
\item Row 7. \(C+At=245/288\le 851/1000\).
\item Row 7. \(C+Bt=49/72\ge 680/1000\).
\item Row 7. \(1+R_-t=5821/5184\ge 1122/1000\).
\end{itemize}
\S\ref{hc:5} uses \(p\le6/25\) in its mean bounds only at \(k=0,1\); with the two signs above, its last step gives a term in the support with \(\Phi\le39/40\).

\textbf{Trace.} The \(H/P\) of each rounding is \(\ge(7/24-p)\max(q,f)\) by the permission bounds, and \(\max(q,f)\ge1/2\). For \(p\le6/25\) this gives \(H/P\ge31/1200\). For \(p\ge6/25\) the third coordinate of \(Y\) is \(pq\ge3/100\). In both cases \(\rho>1/45\), since \(\|X\|\le10/9\). The columns of \(T\) have norm at most \(1+\lambda+2p\le13/6\), and the first row of \(E\) has squared norm \(\le2/9\). Thus \(\Theta\le(2(13/6)^2+2/9)/\rho<450\), since \(2(13/6)^2+2/9=173/18<10\).\hfill\(\square\)

\subsubsection{The \texorpdfstring{\(0\le r\le P/Q\)}{0 \textle{} r \textle{} P/Q} side of the residual domain}\label{hc:10}

\textbf{Statement B.7.} For \(P-Q\ne1,\ 1<Q<8,\ P/Q<24/7\) and \(0\le r\le P/Q\), coverage holds with \(\Phi\le39/40,\ \Theta\le235\).

Write \(t=P-Qr\ge0\), \(\delta=P-Q>0\), \(L=1+r^2+t^2\). If \(r^2+t^2\ge13/3\), \S\ref{hc:2} applies.
For that same triple, \(b=0\), so the bounds \(h=\rho\le1\), \(|\xi|\le Q\), and \(1/h\le\sqrt{1+(P/Q)^2}\) in the proof of Statement B.2 give \(\Theta_D\le1+\sqrt{1+(P/Q)^2}(1+Q^2)\).
Its trace bound here is \(\Theta<1+(18/5)(1+8^2)=235\) since \(1+(24/7)^2<(18/5)^2\). Thus suppose \(0\le r,t\le21/10\), which follows from \(r^2+t^2<13/3<(21/10)^2\).

\textbf{If \(r\le1,\ t\ge1\)}, the gain of \(V(1,0,0)\) is \(2t-1\), and
\(3(2t-1)-(2+t^2)=(t-1)(5-t)\ge0\). Thus the threshold \(L/3\) of \S\ref{hc:6} holds.

\textbf{If \(r\ge1\) and \(\delta>1\)}, use \(V(1,0,1)\) for \(t\ge7/10\). Its gain is \(2(r+t)-2\), and it is \(\ge L/2\), since \((r-2)^2+(t-2)^2\le1+169/100<3\). For \(t\le7/10\), \(V(0,0,1)\) meets the threshold of \S\ref{hc:6}. Indeed, \(5(2r-1)-2(1+r^2+49/100)\) is concave and equals \(1/50,\ 21/5\) at the two endpoints \(1,21/10\).

\textbf{If \(r\ge1\) and \(\delta<1\)}, then \(t\le1\). The gain \(\Delta_W=2(r+t)-1-t^2\) satisfies \(\Delta_W\ge(7/15)L\) on \([1,21/10]\times[0,1]\). The difference is concave, and at the four vertices \((1,0),(1,1),(21/10,0),(21/10,1)\) it equals \(1/15,\ 3/5,\ 1013/1500,\ 1813/1500\). Thus \(W\) is permitted and contracts.

It remains to consider \(r\le1,t\le1\). We have \(r+t>1\) from \(P>Q\) and \(Q>1\), and \(\delta=Q(r-1)+t<1\) by the exclusion of the wall. For \(r\in[3/5,1]\), \(W\) meets the same threshold. On the trapezoid \(1-r\le t\le1\), the two new values of the concave difference at the endpoint \(r=3/5\) are \(49/375\) for \(t=2/5\), and \(37/375\) for \(t=1\). The values at the endpoint \(r=1\) are given above.

{\emergencystretch=3em For \(r\le3/5\) and \(t\ge17/20\), the relative gain of \(V(1,0,0)\) is \(\ge(7/10)/(833/400)=280/833>1/3\). We used the increase of \((2t-1)/(1+r^2+t^2)\) for \(t\le1\), whose derivative has the sign of \(1+r^2+t-t^2\). For \(4/5\le t\le17/20\) and \(r\le3/5\), the same relative gain is \(\ge3/10\) and \(\delta\le9/20\). The move \(V(1,0,0)\) then satisfies \(\rho^2\ge13/25\). Indeed, \(n_D^2-(13/25)n_0^2\), after completing the square in \(Q\) with \(P=Q+\delta\), is bounded below by
\[
 \frac{263}{600}-\delta+\frac6{25}\delta^2 \ \ge\
 \frac{277}{7500}>0.
\]
The indicated minimum is at \(\delta=9/20\) since the polynomial decreases on the interval. Thus \(\rho>18/25\) and \(\Phi\le(7/10)/(18/25)=35/36<\gamma_0\).
Here \((18/25)^2=324/625<13/25\).\par}

If \(r\le3/10\) and \(1-r\le t\le4/5\), then \(Q<t/(1-r)\), \(P<t/(1-r)\le 8/7\). For \(V(1,0,0)\), we have \(n_D^2\ge Q^2+1\ge2\). Since \(y\mapsto y/(P^2+y)\) is increasing, \(\rho^2\ge(Q^2+1)/(P^2+Q^2+1)\ge2/(2+P^2)>2/(2+(8/7)^2)=49/81=(7/9)^2\). With \(t\ge7/10\) the relative gain is \(\ge20/79\), so \(\Phi\le (59/79)/(7/9)=531/553<\gamma_0\). In these last two subcases the trace is \(<6\) by \(4/\rho\).

Finally, for \(3/10\le r\le3/5\) and \(1-r\le t\le4/5\), take \(W\). In an interval \([r_0,r_1]\), use \(Q\le Q_{\max}=(4/5)/(1-r_1)\) and \(\delta\le\delta_{\max}=r_1-1/5\). Here are the values used.

\begin{center}
\small
\renewcommand{\arraystretch}{1.12}
\begin{tabular}{@{}lrrrr@{}}
\toprule
\([r_0,r_1]\) & \(Q_{\max}\) & \(\delta_{\max}\) & \(m\le\rho\) & \(\kappa\ge J_W/L\) \\
\midrule
\([3/10,7/20]\) & \(16/13\) & \(3/20\) & \(7/10\) & \(17/25\) \\
\([7/20,9/20]\) & \(16/11\) & \(1/4\) & \(13/20\) & \(63/100\) \\
\([9/20,3/5]\) & 2 & \(2/5\) & \(14/25\) & \(27/50\) \\
\bottomrule
\end{tabular}
\end{center}

The difference \(n_D^2-m^2 n_0^2\) is
\((1-2m^2)Q^2-2m^2Q\delta+(2-m^2)\delta^2-2\delta+1-m^2\).
The first coefficient is positive, so set \(Q^2=1\) there. Bound the cross term below by setting \(Q=Q_{\max},\ \delta=\delta_{\max}\), and the term \((2-m^2)\delta^2-2\delta\) decreases on \([0,2/5]\). The resulting lower bounds are \(43187/520000,\ 1677/70400,\ 426/15625\), all positive.
In the order of the table, \(1-2m^2\) equals \(1/50,\ 31/200,\ 233/625\) and the derivative \(2(2-m^2)\delta-2\) attains at \(\delta=2/5\) its maxima \(-99/125,\ -369/500,\ -2034/3125\) on the interval.

For the ratio \(J_W/L\), use the convexity of \(J_W-\kappa L=(2-\kappa)-2(r+t)+(1-\kappa)r^2+(2-\kappa)t^2\) on each trapezoid. The two vertices on each edge are \(t=1-r,4/5\). The differences \(\kappa L-J_W\) are printed below.

\begin{center}
\small
\renewcommand{\arraystretch}{1.12}
\begin{tabular}{@{}lrr@{}}
\toprule
Interval in \(r\) & At endpoint \(r_0\), \(t=1-r_0,\ 4/5\) & At endpoint \(r_1\), \(t=1-r_1,\ 4/5\) \\
\midrule
\([3/10,7/20]\) & \(11/2500,\ 16/2500\) & \(831/10000,\ 24/250\) \\
\([7/20,9/20]\) & \(117/20000,\ 63/8000\) & \(2813/20000,\ 7131/40000\) \\
\([9/20,3/5]\) & \(13/2500,\ 249/20000\) & \(88/625,\ 6/25\) \\
\bottomrule
\end{tabular}
\end{center}

We obtain \(\Phi\le\kappa/m\), whose values are \(34/35,\ 63/65,\ 27/28\), all \(<39/40\). The trace is \(\le5/m<10\). This completes the directions with \(t\ge0\).\hfill\(\square\)

\subsubsection{The \texorpdfstring{\(r>P/Q\)}{r > P/Q} side and the pivot \texorpdfstring{\(Q-1\)}{Q \textminus{} 1}}\label{hc:11}

\textbf{Statement B.8.} For \(1<Q<8,\ P/Q<24/7,\ r>P/Q\), coverage holds with \(\Phi\le39/40,\ \Theta\le600\).

Write \(w=Qr-P>0\), \(d=w/r\), \(x=1/r\in(0,1)\), \(\zeta=(1,-r,w)\). If \({\cal D}\) from \S\ref{hc:1} applies, or if either of the cones for \(V(0,0,1)\) and \(V(0,1,0)\) from \S\ref{hc:6} applies, the result follows. Suppose they fail. From \(w^2/(1+r^2)<3\) we have \(d<\sqrt6<5/2\). The two remaining gains impose
\[
 d^2>G(x)=5x-1-\frac72 x^2,\qquad 8d-d^2<5+x^2.
\]
The second forces \(d<6/7<1\) since \(8d-d^2\) increases on \([0,5/2]\) and equals \(300/49>6\) at \(6/7\).

\textbf{The gap between the two ranges.} For \(5/4\le r\le8/5\), \(x\in[5/8,4/5]\). The second inequality requires \(d<4/5\) since \(8(4/5)-(4/5)^2=144/25>141/25=5+(4/5)^2\). Now \(G\) is concave and its values at the two endpoints are \(97/128,19/25\), above \(16/25\). This contradicts the first inequality. For \(8/5\le r\le17/8\), \(x\in[8/17,5/8]\), and \(8(3/4)-(3/4)^2=87/16>345/64=5+(5/8)^2\). Thus \(d<3/4\). The values of \(G\), \(167/289,97/128\), exceed \(9/16\). This range is also impossible.

\textbf{The small range \(1<r<5/4\).} By concavity of \(G\) on \([4/5,1]\), \(d^2>1/2\), hence \(d>7/10\). Set \(\beta=Q-1>0,\ B=1+\beta^2,\ A=1+Q^2\). The move \(V(0,1,1)\) gives \(H=P-Q+1>0\) and the covector \((1,1-r,-(1-d)r)\). Thus \(J_D\le1+1/16+9/64=77/64\), while \(L=1+r^2(1+d^2)\ge5/2\). From \(P=r(Q-d)>Q\) we obtain \(Q>rd/(r-1)>7/2\), so \(\beta>5/2\) and \(A/B\le1+2/\beta+1/\beta^2<49/25\). Cauchy--Schwarz gives \(P^2/B\le(1+(1-d)^2)r^2<109/64\). With \(n_D^2\ge B\), it follows that \(n_0/n_D<2\), since \(49/25+109/64<4\). Thus \(\Phi<77/80<\gamma_0\), \(\Theta<10\).

\textbf{The large range \(r>17/8\).} Take \(b=1\) and \(t_*=(1-d)r=P-\beta r>0\). The two digits \(a,g\) will be chosen so that
\[
 r'=r-g,\quad t'=t_*-a,\quad H=\beta r'+t'>0,\quad r'^2+t'^2\le5/4.
\]
To do this, round the coordinate of greater weight down (weight \(\beta\) for \(r\), 1 for \(t_*\)) and the other coordinate to the nearest integer. At equal weights (\(Q=2\)), either coordinate may be rounded down first. If the weighted sum is \(\le0\), the first residual is \(\le1/2\) since its weight is the greater one and the other residual is \(\ge-1/2\). Then also round the other coordinate down. The two residuals are nonnegative, with sum of squares \(\le1/4+1\). If the weighted sum is zero, both are zero. Then decrement a positive digit by one. Such a digit exists since \(P=\beta g+a>0\) at this stage. The residual then has norm 1 and \(H>0\) whichever positive digit is decremented. These choices preserve \(g\le r+1/2\) and \(a\le t_*+1/2\), since the floor is at most the nearest integer and decrementing reduces the digit. All digits are nonnegative and \(b=1<Q\).

The resulting move has \(J_D=1+r'^2+t'^2\le9/4\). Failure of the cone for \(V(0,0,1)\) gives \(L>5r-5/2\). From \(n_D^2\ge B\) and \(P=(\beta+1-d)r\) we obtain \(n_0/n_D\le\sqrt{8/3+2r^2}\). Indeed, \(8B-3A=5\beta^2-6\beta+2>0\) (discriminant \(-4\)), and \(P^2/B\le(1+(1-d)^2)r^2\le2r^2\) by Cauchy--Schwarz. Thus
\[
 \Phi_D\le\frac{(9/4)\sqrt{8/3+2r^2}}{5r-5/2}.
\]
The right-hand side decreases for \(r>1/2\). The sign of the derivative of \(\sqrt{a+b r^2}/(r-1/2)\) is that of \(-b r/2-a\). At \(r=17/8\), the square is \(30321/33800<(39/40)^2\).

\textbf{Trace in the large range.} For \(r>17/8\), \(5+1/r^2<5+7/16=8(3/4)-(3/4)^2\), so \(d<3/4\). By construction \(g\le r+1/2,\ a\le t_*+1/2\). Since \(r=P/(Q-d)<4P\), we have \(g/n_0<13/3\) using \(n_0>\sqrt3>3/2\). Also \(\beta t_*/P=\beta(1-d)/(\beta+1-d)\le1-d\), and \(\beta/(2n_0)<1/2\), so \(a\beta/n_0<3/2\). Since \(g,a\beta\ge0\), \(|g-a\beta|/n_0<13/3\). For the site with \(b=1\),
\[
 \xi=\frac{P}{n_0}\left(1+\frac{Q-3}{B}\right)
             +\frac{A}{B}\frac{g-a\beta}{n_0},
 \qquad h=(A/B)\,n_D/n_0 .
\]
The factor \(1+(Q-3)/B\) is in \([-1,1]\) for \(Q\le3\) since \(B\ge1\). For \(Q\ge3\), it is at most \(1+1/Q\le4/3\). Thus \(|\xi|<4/3+(8/3)(13/3)=116/9<13\). We have \(h\le8/3\) since \(n_D\le n_0\), and \(1/h\le n_0/\sqrt A\le\sqrt{1+(P/Q)^2}<25/7\). Hence \(\Theta<8/3+(25/7)(1+(116/9)^2)=339937/567<600\).\hfill\(\square\)

\renewcommand{\thesubsubsection}{\thesubsection.\arabic{subsubsection}}
\section{Complements to Sections 3 and 5}\label{app:complements}

\subsection{Two statements of Section 3}\label{app:complements-descent}

\noindent\textbf{Status.} Every statement of this subsection is \emph{proved (written, not mechanized)}; none rests on a computer-assisted step.

\noindent The notation is that of \S3.

\begin{proposition}[coordinatewise monotonicity]\label{prop:mono}
{\emergencystretch=3em For every sorted admissible state and every move in its window, each real coordinate is
non-increasing: $x_i'\le x_i$ for all $i$ (same position). In particular
$\max_i x_i$ is non-increasing along every orbit.\par}
\end{proposition}

\begin{proof}
For $V(A,B,g)$ acting on $(x_1,x_2,x_3)$: the window constraints include
$x_2-Bx_3\ge0$ and $Vx>0$ (\S1), and one
rewrites $x_1'=x_1-g(x_2-Bx_3)-Ax_3\le x_1$, $x_2'=x_2-Bx_3\le x_2$,
$x_3'=x_3$. For $W$: $x_1'=x_1-x_2\le x_1$, $x_2'=x_2$,
$x_3'=x_3-(x_1-x_2)\le x_3$, the window requiring $x_1-x_2\ge 0$ resp.\ the
displayed positivity.
\end{proof}

\begin{lemma}[ratio--height bound]\label{lem:rbound}
For every admissible state with $m(s)\le m^*$,
\[
r\;\le\;\max\bigl(12\,m^*\delta,\ (8H)^{1/3}\bigr).
\]
\end{lemma}

\begin{proof}
From $1\le \lvert N(u_3)\rvert=x_3\lvert\sigma_c(u_3)\rvert^2$ and
$\lvert\sigma_c(u_3)\rvert\le\lvert\bar\zeta\rvert x_3+\sqrt T$:
$r=x_1/x_3\le x_1(\lvert\bar\zeta\rvert x_3+\sqrt T)^2\le
2\lvert\bar\zeta\rvert^2x_1x_3^2+2x_1T$. From
$H\ge \lvert N(u_1)\rvert=x_1\lvert\bar\zeta x_1+w_1\rvert^2\ge
\lvert\bar\zeta\rvert^2x_1^3/2-x_1T$, by
$\lvert a+b\rvert^2\ge\lvert a\rvert^2/2-\lvert b\rvert^2$ and $\lvert w_1\rvert^2\le T$:
$\lvert\bar\zeta\rvert^2x_1^3\le2H+2x_1T$. Substituting, and using
$x_1T\le m^*\delta$ and $4m^*\delta\le4m^*\delta\,r^2$ ($r>1$): $r^3\le4H+6m^*\delta\,r^2$. If $4H\ge6m^*\delta\,r^2$, then $r^3\le8H$; otherwise $r^3<12m^*\delta\,r^2$, that is, $r<12m^*\delta$. Whence the display.
\end{proof}

\subsection{Proofs of two counting statements of Section 5}\label{app:complements-counting}

\begin{proof}[Proof of Proposition~\ref{prop:s8-regulator-free}]\leavevmode\\
Displays (R1)--(R3) are those of Proposition~\ref{prop:s8-regulator-free}.
First derive the aspect specialization.  The cap relation gives
\[
 M_{\mathrm{bd}}\delta\leq\frac{B^{1/3}}{6400},
\]
and hence
\[
 12M_{\mathrm{bd}}\delta<2B^{1/3}=(8B)^{1/3}.
\]
Together with \(H(s)\leq B\), (R3) implies (R1).

We count one component.  For \(0\neq u\in O\), multiplication by \(u\) is
an injective endomorphism of the additive lattice \(O\), and
\[
 [O:uO]=|N_{K/\Q}(u)|.
 \tag{R4}
\]
Moreover
\[
 uO=vO\quad\Longleftrightarrow\quad v/u\in O^\times.
 \tag{R5}
\]
If the real embeddings of \(u,v\) are positive, this unit is positive.
Thus positive-unit associate classes of components of norm at most \(B\)
inject into sublattices of \(O\simeq\Z^3\) of index at most \(n\).

Hermite normal form~\cite{Co93} shows that the number of sublattices of \(\Z^3\) of
index exactly \(d\) is
\[
 a_3(d)=\sum_{abc=d}bc^2\qquad\text{\cite{LS03}}.
\]
Therefore one component has at most \(A_3(n)\) associate classes and three
ordered components have at most \(A_3(n)^3\) triples of individual classes.
The elementary estimate
\[
\begin{aligned}
 A_3(n)
 &=\sum_{bc\leq n}bc^2\left\lfloor\frac{n}{bc}\right\rfloor\\
 &\leq n\sum_{c\leq n}c\left\lfloor\frac nc\right\rfloor
 \leq n^3
\end{aligned}
 \tag{R6}
\]
will give the second inequality in (R2).

It remains to count relative unit exponents without a regulator.  We first
prove the uniform spacing
\[
 \sigma_r(\eta)>1,\quad \eta\in\mathcal O_K^\times
 \quad\Longrightarrow\quad \sigma_r(\eta)\geq\frac54.
 \tag{R7}
\]
Such a unit is nonrational and has degree three.  Write
\(\lambda=\sigma_r(\eta)>1\).  Put \(z=\sigma_c(\eta)\). Since the other two conjugates are nonreal
and their squared modulus is \(1/\lambda\), the minimal polynomial is
\[
 f(X)=X^3-aX^2+bX-1,\qquad a,b\in\Z.
\]
If \(1<\lambda<5/4\), then
\[
 a=\lambda+2\operatorname{Re}z
 >\lambda-\frac2{\sqrt\lambda}>-1,
\]
so \(a\geq0\).  The polynomial has only one real root, whence
\(f(1)<0<f(5/4)\).  The first inequality gives \(b<a\), hence
\(b\leq a-1\), whereas the second gives
\[
 0<64f(5/4)=61-100a+80b
 \leq-19-20a<0,
\]
a contradiction.  This proves (R7).

Fix one of the ordered triples of individual associate classes and choose
positive representatives \(a_1,a_2,a_3\).  The positive unit group of a
complex cubic order has rank one; choose its generator \(\eta\) with
\(\sigma_r(\eta)>1\).  Every state with these three individual classes is
uniquely
\[
 (a_1\eta^{k_1},a_2\eta^{k_2},a_3\eta^{k_3}),
 \qquad k_i\in\Z.
\]
After quotienting by common multiplication, normalize \(k_1=0\).  The
sorting and aspect conditions in (R1) give, for \(i=2,3\),
\[
 R_B^{-1}\leq
 \frac{\sigma_r(a_i)\sigma_r(\eta)^{k_i}}
      {\sigma_r(a_1)}
 \leq1.
\]
Thus each \(k_i\) lies in an interval of length at most
\[
 \frac{\log R_B}{\log\sigma_r(\eta)}
 \leq\frac{\log R_B}{\log(5/4)}.
\]
There are at most \(c_{\mathrm{cnt}}(B)\) choices for each exponent and at most
\(c_{\mathrm{cnt}}(B)^2\) pairs.  Multiplying by the \(A_3(n)^3\) individual-class choices
and using (R6) proves (R2).
\end{proof}

\begin{proof}[Proof of Corollary~\ref{cor:Lp}]\leavevmode\\
\emph{(a), ambient count.}  Let $\mathcal{T}_{\mathrm{cnt}}(B,R)$ be the set of triples of nonzero
elements of $\OK$ forming a $\Q$-basis of $K$ with $x_1\ge x_2\ge x_3>0$,
$H\le B$ and $x_1/x_3\le R$.  For $R=(8B)^{1/3}$, the bound
$\#(\mathcal{T}_{\mathrm{cnt}}(B,R)/U^+)\le A_3(n)^3c_{\mathrm{cnt},R}^2\le n^9c_{\mathrm{cnt},R}^2$ is Proposition~\ref{prop:s8-regulator-free},
display~(R2), for the order $\OK$, whose positive unit group is $U^+$.  For
general $R$ we write the argument.

\emph{Individual classes.}  For $0\ne u\in\OK$, multiplication by $u$ is an
injective endomorphism of $\OK\simeq\Z^3$ of determinant $N(u)$, so
$[\OK:u\OK]=|N(u)|$.  If $u\OK=v\OK$, then $v/u$ and $u/v$ lie in $\OK$, so
$v/u\in\OK^\times$, and $v/u\in U^+$ if $\sigma_r(u),\sigma_r(v)>0$.  Hence
the $U^+$-classes of elements $u$ with $\sigma_r(u)>0$, $|N(u)|\le n$ inject
into the subgroups of $\Z^3$ of index at most $n$.

\emph{Triangular normal form.}  Let $\Lambda\subseteq\Z^3$ have finite index.
Let $a\Z$ be its image under the first coordinate, $\Lambda'=\Lambda\cap
(\{0\}\times\Z^2)$, $b\Z$ the image of $\Lambda'$ under the second
coordinate, and $\Lambda''=\Lambda'\cap(\{0\}^2\times\Z)=c\Z e_3$; then
$a,b,c\ge1$, and $[\Z^3:\Lambda]=a\,[\Z^2:\Lambda']=abc$ (the coordinate
projections give $\Z^3/(\Lambda+\{0\}\times\Z^2)\simeq\Z/a\Z$ and
$(\Lambda+\{0\}\times\Z^2)/\Lambda\simeq(\{0\}\times\Z^2)/\Lambda'$, and
likewise for $\Lambda'$).  There are unique
$v_2=(0,b,t)\in\Lambda'$ with $0\le t<c$ (the elements of $\Lambda'$ with
second coordinate $b$ form a coset of $\Lambda''$) and
$v_1=(a,r,s)\in\Lambda$ with $0\le r<b$, $0\le s<c$ (the elements of
$\Lambda$ with first coordinate $a$ form a coset of $\Lambda'$; fixing $r$
leaves a coset of $\Lambda''$); $(v_1,v_2,ce_3)$ is a basis of $\Lambda$.
Conversely every $(a,b,c,r,s,t)$ in these ranges gives a subgroup with these
invariants and these reduced vectors, so distinct data give distinct
subgroups.  So the number of subgroups of index $d$ is $a_3(d)$, the number
of index at most $n$ is $A_3(n)$, and
$A_3(n)=\sum_{bc\le n}bc^2\lfloor n/(bc)\rfloor\le n\sum_{c\le n}
c\lfloor n/c\rfloor\le n^3$.

\emph{Unit spacing.}  Let $\eta\in\OK^\times$ with
$\lambda=\sigma_r(\eta)>1$.  Then $\lambda\ge5/4$ by (R7) in the proof of Proposition~\ref{prop:s8-regulator-free}
(there $|z|^2=1/\lambda$ for the other conjugates $z,\bar z$ of $\eta$, as its norm $\lambda|z|^2$ is positive, hence $1$);
as $5/4$ is not an algebraic integer, $\lambda>5/4$.

\emph{Exponents.}  By Dirichlet's unit theorem, $\OK^\times=\{\pm\eta^k\}$
for some $\eta\in U^+$ with $\lambda=\sigma_r(\eta)>1$, so $U^+=\langle\eta
\rangle$, torsion-free.  Fix three individual classes with positive
representatives $a_1,a_2,a_3$.  The triples with these classes are uniquely
$(a_1\eta^{k_1},a_2\eta^{k_2},a_3\eta^{k_3})$; each $U^+$-class of triples has
exactly one member with $k_1=0$.  For it, $x_1\ge x_i\ge x_3\ge x_1/R$ gives
$R^{-1}\le\sigma_r(a_i)\lambda^{k_i}/\sigma_r(a_1)\le1$ ($i=2,3$), so $k_i$
lies in a closed interval of length $\log R/\log\lambda\le\log R/\log(5/4)$,
which contains at most $c_{\mathrm{cnt},R}$ integers.  Hence $\#(\mathcal{T}_{\mathrm{cnt}}(B,R)/U^+)\le
A_3(n)^3c_{\mathrm{cnt},R}^2\le n^9c_{\mathrm{cnt},R}^2$.

\emph{Injection.}  $B_L(B,R)\subseteq \mathcal{T}_{\mathrm{cnt}}(B,R)$.  If $s,s'\in B_L(B,R)$ and
$s'=\varepsilon s$ with $\varepsilon\in U^+$, then
$\varepsilon L=\sum\Z\varepsilon u_i=\sum\Z u'_i=L$, so $\varepsilon\in
U_L^+$.  Thus $B_L(B,R)/U_L^+\to \mathcal{T}_{\mathrm{cnt}}(B,R)/U^+$ is injective, which proves (a).

\emph{(b).}  The states of $\cS(L)$ are admissible states of \S3 with ambient
order $\OK$ (Lemma~\ref{lem:A}), with $\delta=\delta_L$.  By Lemma~\ref{lem:rbound}, with $m^*=M_{\mathrm{bd}}$, $x_1/x_3\le\max(12M_{\mathrm{bd}}\delta_L,(8H)^{1/3})$.  If
$B\ge(6400M_{\mathrm{bd}}\delta_L)^3$, this aspect bound, which is display~(R3) of Proposition~\ref{prop:s8-regulator-free}, gives $x_1/x_3\le(8B)^{1/3}$ by the sentence following that display; apply (a) with $R=(8B)^{1/3}$,
for which $c_{\mathrm{cnt},R}=c_{\mathrm{cnt}}(B)$.
Finally $C_H(M_{\mathrm{bd}},\delta)\ge4C_1^2=4\bigl(4\cdot40^3
(M_{\mathrm{bd}}\delta)^{3/2}\bigr)^2=64\cdot40^6(M_{\mathrm{bd}}\delta)^3=(6400M_{\mathrm{bd}}\delta)^3$.

\emph{(c).}  For $u\in U^+$, multiplication by $u$ is a group automorphism of
$\OK$ mapping $L$ onto $uL$, so $[\OK:uL]=d$.  The orbit $\{uL:u\in U^+\}$
is therefore contained in the set of subgroups of index $d$ of $\OK\simeq\Z^3$,
of cardinality $a_3(d)$, and by orbit--stabilizer it has $\ell$ elements.  Since
$\OK^\times=\{\pm1\}\times U^+$ and $-1$ stabilizes $L$,
$\operatorname{Stab}_{\OK^\times}(L)=\{\pm1\}\times U_L^+$ has the same index.

\emph{(d).}  Put $f(X)=X^3-X-1$. Then $\disc(X^3-X-1)=-4(-1)^3-27(-1)^2=-23$ is squarefree, so
$\OK=\Z[\alpha]$, and $K$ has signature $(1,1)$ since the discriminant is
negative.  $L\supseteq2\OK$, $[\OK:L]=2$,
and $\alpha\cdot\alpha=\alpha^2\notin L$, so $L$ is not an order;
$a_3(2)=1+2+4=7$.  $\alpha(\alpha^2-1)=1$, so $\alpha\in U^+$; $f(1)=-1<0$
and $f(3/2)=7/8>0$ give $1<\alpha<3/2<(5/4)^2$.  If $\alpha=\eta^r$ with
$U^+=\langle\eta\rangle$, $\sigma_r(\eta)>1$, then $r\ge1$ and
$\alpha\ge(5/4)^r$ by the unit spacing, so $r=1$: $U^+=\langle\alpha\rangle$.
As $2\OK\subseteq\alpha^kL$, $\alpha^kL=L$ if and only if $\bar\alpha^k\bar
L=\bar L$ in $\OK/2\OK=\mathbb F_2[X]/(X^3+X+1)\simeq\mathbb F_8$, where
$\bar L$ is a plane.  $\bar\alpha\ne1$ has order $7$ in $\mathbb F_8^\times$.
The stabilizer of $\bar L$ in $\mathbb F_8^\times$ is a subgroup of the group
of prime order $7$; it is not all of $\mathbb F_8^\times$, since a plane
stable under $\mathbb F_8^\times$ would be an $\mathbb F_8$-subspace of
$\mathbb F_2$-dimension $2$.  So it is trivial, $U_L^+=\langle\alpha^7\rangle$
and $\ell=7$. \qedhere
\end{proof}

\end{document}